\documentclass[11pt]{article}

\usepackage[T1]{fontenc}
\usepackage{lmodern}
\usepackage{enumitem}
\usepackage{booktabs}
\usepackage{float}
\usepackage{amsmath,amssymb,amsthm,mathtools}
\usepackage[numbers,sort&compress]{natbib}
\usepackage[colorlinks=true,linkcolor=blue,citecolor=blue,urlcolor=blue]{hyperref}
\hypersetup{
  pdftitle={Set-coloring Erd\H{o}s--Gy\'arf\'as functions},
  pdfauthor={Guantao Chen, Qiong Fan, Chunxiang Wang},
  pdfkeywords={
    Generalized Ramsey function,
    Set-coloring,
    Fractional coloring,
    Forbidden submatchings,
    Probabilistic rounding
  },
  pdfdisplaydoctitle=true
}
\usepackage[margin=1in]{geometry}

\allowdisplaybreaks

\newtheorem{theorem}{Theorem}
\newtheorem{lemma}{Lemma}[section]
\newtheorem{dpmatching}[lemma]{Theorem}
\newtheorem{claim}{Claim}[section]

\newtheorem{corollary}{Corollary}[section]

\newtheorem{example}{Example}[section]

\theoremstyle{definition}
\newtheorem*{definition*}{Definition}

\title{Set-coloring Erd\H{o}s--Gy\'arf\'as functions}
\author{Guantao Chen\thanks{Department of Mathematics and Statistics, Georgia State University, Atlanta, GA 30303} 
\and 
Qiong Fan\thanks{School of Mathematics and Statistics, Central China Normal University, Wuhan, China. Corresponding author: xfanqiong@ccnu.edu.cn} 
\and
Chunxiang Wang\thanks{School of Mathematics and Statistics, Central China Normal University, Wuhan, China}}

\begin{document}

\date{}

\maketitle
\begin{abstract}
We extend the Erd\H{o}s--Gy\'arf\'as function from ordinary
edge-colorings to set-colorings. For integers $n\ge p\ge3$,
$s\ge1$, and $1\le q\le s\binom p2$, let $f_s(n,p,q)$ denote
the minimum integer $r\ge s$ for which there is an assignment
of an $s$-subset of $\{1,\ldots,r\}$ to each edge of $K_n$
such that the union of the assigned sets on every copy of
$K_p$ has size at least $q$.

For fixed integers $p,q,s$ with $s<q\le s\binom p2$, put
$b=s\binom p2-q+1$ and $\gamma_s=(p-2)/b$.
The classical bound of Erd\H{o}s and Gy\'arf\'as for $s=1$
extends to $f_s(n,p,q)=O_{p,q,s}(n^{\gamma_s})$.
We show that
\[
 f_s(n,p,q)
 =O_{p,q,s}\!\left(\frac{n^{\gamma_s}}{(\log n)^{1/b}}\right)
 \quad\text{if}\quad
 \gamma_s\notin\left\{\frac1t,\frac2t:\ t \in \{1,2,\ldots ,s\}\right\},
\]
whereas $f_s(n,p,q)=\Theta_{p,q,s}(n^{\gamma_s})$ at the
exceptional exponents. We also determine the subpolynomial,
linear, and quadratic growth thresholds for $p\ge4$. 
Near the maximum requirement, we prove the exact identity 
\( f_s(n,p,s\binom p2-d)=(s-1)\binom n2+f_1(n,p,\binom p2-d) \) 
for $p\ge4$ and integers $0\le d\le\min\{(p-4)/2,(p+6)/4\}$.
For \(p=4\) and fixed \(s\), we prove
\(f_s(n,4,6s-1)=(s-1/6)n+o_s(n)\).
At the quadratic threshold for every fixed even \(p\ge6\),
we determine the leading term uniformly in \(s\).
In particular, for every fixed $s\ge1$,
\(
 f_s(n,6,15s-1)
 =\left(s-\frac16\right)\binom n2+O(n),
\)
where the error term vanishes for \(n\equiv1,4\pmod{12}\). This extends the corresponding
six-vertex results of Bennett, Cushman, and Dudek to
set-colorings. 
Finally, for fixed $n,p,q$ with $1\le q\le \binom p2$, a linear
program on color supports identifies
$\lim_{s\to\infty}f_s(n,p,sq)/s$ and yields eventual affine
periodicity. 
\end{abstract}



\medskip

\section{Introduction}\label{sec:intro}

The \emph{generalized Ramsey number} $f(n,p,q)$, also known as the
\emph{Erd\H{o}s--Gy\'arf\'as function}, is the minimum number of
colors in an edge-coloring of $K_n$ in which every copy of $K_p$
receives at least $q$ distinct colors. Erd\H{o}s and
Gy\'arf\'as~\cite{EG} established a general upper bound and
determined, for each fixed $p\ge4$, the thresholds for linear and
quadratic growth as $n\to\infty$. Conlon, Fox, Lee, and
Sudakov~\cite{CFLS} proved that $f(n,p,p-1)=n^{o(1)}$ for every
fixed $p\ge4$, thereby identifying $p-1$ as the largest requirement
$q$ for which $f(n,p,q)$ is subpolynomial in $n$. Subsequently,
Bennett, Cushman, and Dudek~\cite{BCDthresholds} obtained sharper
estimates at the linear and quadratic thresholds. Inspired by
set-coloring Ramsey theory, initiated by Erd\H{o}s, Hajnal, and
Rado~\cite{EHR}, we extend $f(n,p,q)$ as follows.

\begin{definition*}[Set-coloring Erd\H{o}s--Gy\'arf\'as function]
For integers $n\ge p\ge3$, $s\ge1$, and
$1\le q\le s\binom p2$, let $f_s(n,p,q)$ be the least integer
$r\ge s$ for which there is an assignment
$\psi:E(K_n)\longrightarrow\binom{[r]}s$ such that
\(
 \left|\bigcup_{e\in E(K_n[P])}\psi(e)\right|\ge q
\)
for every $p$-vertex set $P\subseteq V(K_n)$.

Here $[r]=\{1,\ldots,r\}$. We call
$\psi(e)$ the \emph{label} of $e$ and write $S_e=\psi(e)$.
We say that the coloring is \emph{admissible} for $q$ if
it satisfies the union condition above. For $s=1$ we also
call it a \emph{$(p,q)$-coloring}.
\end{definition*}

Thus $f_1(n,p,q)=f(n,p,q)$.  
Note that if $q\le s$, then $f_s(n,p,q)=s$, and if
$p\ge4$ and $q=s\binom p2$, then $f_s(n,p,q)=s\binom n2$.
For $p=3$, the full-union condition instead gives
$f_s(n,3,3s)=s\chi'(K_n)$, where $\chi'(K_n)=n-1$ for even $n$
and $\chi'(K_n)=n$ for odd $n$. Indeed, the edges carrying
any one color form a matching, so at least
$s\binom n2/\lfloor n/2\rfloor=s\chi'(K_n)$ colors are needed.
Equality follows by replacing each color of an optimal proper
edge-coloring by its own set of $s$ colors.

For convenience, set $f_s(n,p,q)=\infty$ if $q>s\binom p2$.
Throughout this paper, we restrict our attention to the range $s\le q\le s\binom{p}{2}$. 
Put $b=s\binom{p}{2}-q+1$ and $\gamma_s=(p-2)/b$. 
For $2\le q\le \binom{p}{2}$, Erd\H{o}s and Gy\'arf\'as~\cite{EG}
obtained the general upper bound
$f(n,p,q)=O_{p,q}(n^{\gamma_1})$.
Their local-lemma argument extends to set-colorings and gives
$f_s(n,p,q)=O_{p,q,s}(n^{\gamma_s})$ for $s<q\le s\binom{p}{2}$.
Our first result identifies precisely when this power of $n$
is correct up to a constant factor. The exceptional exponents
form the set
\[
 \mathcal E_s=\left\{\frac1t,\frac2t: \ t\in[s]\right\}.
\]
For every other value of $\gamma_s$, we obtain a logarithmic
saving. For $s=1$, the logarithmic improvement when
$\gamma_1$ is nonintegral was obtained by Bennett, Delcourt,
Li, and Postle~\cite{BDLPnonintegral}. 
For \(\gamma_1>2\), the trivial upper bound \(f(n,p,q)\le\binom n2\) is already stronger.

%-----------------------
%Theorem 1
%-----------------------

\begin{theorem}
\label{sharp:thm:log-dichotomy}
Fix integers $p\ge3$, $s\ge1$, and $s<q\le s\binom{p}{2}$. 
\begin{enumerate}[label=\textup{(\roman*)}]
\item If $\gamma_s\notin\mathcal E_s$, then
 \(f_s(n,p,q)
 =O_{p,q,s}\!\left(
 \frac{n^{\gamma_s}}{(\log n)^{1/b}}\right)\).
\item If $\gamma_s\in\mathcal E_s$, then \(
 f_s(n,p,q)=\Theta_{p,q,s}(n^{\gamma_s}) \).
\end{enumerate}

Consequently, the bound $O_{p,q,s}(n^{\gamma_s})$ is
sharp up to a constant factor if and only if
$\gamma_s\in\mathcal E_s$.
\end{theorem}

The dependence of the exceptional exponents on the label
size can already be seen for \(p=4\).
For \(q=6s\) and \(q=6s-1\), the corresponding exponents
\(2\) and \(1\) are exceptional for every \(s\ge1\).
For \(q=6s-2\), however, we have \(b=3\) and
\(\gamma_s=2/3\), which is exceptional if and only if
\(s\ge3\). Thus Theorem~\ref{sharp:thm:log-dichotomy}
gives, for example,
\[
 f_2(n,4,10)
 =O\bigl(n^{2/3}(\log n)^{-1/3}\bigr),
 \qquad
 f_3(n,4,16)=\Theta(n^{2/3}).
\]

\medskip

%-----------------------
%Corollary 1.1
%-----------------------

For every  $q\le s\binom{p}{2}$, 
\(
 f_s(n,p,q)\le f_s(n, p, s\binom{p}{2})\le s\binom n2=O_s(n^2).
\)
It is therefore natural to determine how the growth of $f_s(n,p,q)$
as $n\to\infty$ depends on $q$. Since $f_s(n,p,q)$ is nondecreasing
in $q$, we consider the following three thresholds.
Let \(q_{\rm subpol}\) be the largest integer \(q\) for which
\(f_s(n,p,q)=n^{o(1)}\). Let \(q_{\rm lin}\) and
\(q_{\rm quad}\) be the least integers \(q\) for which
\(f_s(n,p,q)\) has order \(n\) and \(n^2\), respectively.
The following corollary shows that these thresholds are well defined and satisfy
\begin{equation}\label{eq:threshold-values}
 q_{\rm subpol}=s(p-1),\qquad
 q_{\rm lin}=s\binom p2-p+3,\qquad
 q_{\rm quad}=s\binom p2-\lfloor p/2\rfloor+2.
\end{equation}
When $s=1$, these formulas match the linear and quadratic
thresholds of Erd\H{o}s and Gy\'arf\'as~\cite{EG} and the
subpolynomial threshold of Conlon, Fox, Lee, and
Sudakov~\cite{CFLS}.

\begin{corollary}
\label{sharp:cor:thresholds}
Fix integers $p\ge4$ and $s\ge1$.
As $n\to\infty$, the following statements hold. 

\begin{enumerate}[label=\textup{(\roman*)}]
\item \( f_s(n,p,s(p-1))
   =n^{o(1)}\) and  \(
f_s(n,p,s(p-1)+1)
   =\Omega(n^{1/[s(p-2)]}) 
 \). 

\item
For every integer $t$ with $1\le t\le s$,
\[
 f_s(n,p,s\tbinom{p}{2}-t(p-2)+1)
   =\Theta(n^{1/t}),\quad 
 f_s(n,p,s\tbinom{p}{2}-t(p-2))
   =o(n^{1/t}).
\]
These estimates also hold for \(p=3\). 

\item
\(
 f_s(n,p,s\binom{p}{2}-\lfloor p/2\rfloor+2)
   =\Theta(n^2), \quad
 f_s(n,p,s\binom{p}{2}-\lfloor p/2\rfloor+1)
   =o(n^2)\).

\item
If $p$ is even, then for every odd integer $t$ with
$3\le t\le s$,
\[
 f_s(n,p,s\tbinom{p}{2}-\frac{t(p-2)}2+1)
   =\Theta(n^{2/t}),\quad 
 f_s(n,p,s\tbinom{p}{2}-\frac{t(p-2)}2)
   =o(n^{2/t}).
\]
\end{enumerate}
\end{corollary}

\medskip

%-----------------------
%Corollary 1.2
%-----------------------

Parts~\textup{(ii)} and~\textup{(iv)} of
Corollary~\ref{sharp:cor:thresholds} determine the exact
thresholds for a family of sublinear powers of \(n\). 
We now turn to the leading coefficients at the exceptional
exponents.
The proof of Theorem~\ref{sharp:thm:log-dichotomy}
gives explicit upper and lower bounds on
\(f_s(n,p,q)/n^{\gamma_s}\).
When the leading terms agree, we obtain an asymptotic
formula with a power-saving error term.
Write \((x)_t=x(x-1)\cdots(x-t+1)\) for the falling factorial.

\begin{corollary}\label{sharp:cor:coefficients}
Fix integers \(p\ge3\), \(s\ge1\) and \(1\le t\le s\).
There exists \(0<\varepsilon<1/t\) such that the following
estimates hold as \(n\to\infty\). Both \(\varepsilon\) and
the implicit constants may depend on \(p,s,t\).

\begin{enumerate}[label=\textup{(\roman*)}]
\item We have
\[
 \left(\frac{(p-1)(s)_t}{2(p-2)}\right)^{1/t}
 -O(n^{-1})
 \le \frac{f_s(n,p,s\tbinom{p}{2}-t(p-2)+1)}{n^{1/t}}
 \le (s)_t^{1/t}+O(n^{-\varepsilon}).
\]
Moreover, for \(p=3\),
\(
 f_s(n,3,3s-t+1)
 =(s)_t^{1/t}n^{1/t}+O(n^{1/t-\varepsilon}).
\)

\item If \(p\) is even and \(t\) is odd, then
\[
 \left(\frac{(s)_t}{p-2}\right)^{1/t}
 -O(n^{-1})
 \le \frac{f_s(n,p,s\tbinom{p}{2}-t(p-2)/2+1)}{n^{2/t}}
 \le \left(\frac{(s)_t}{2}\right)^{1/t}
 +O(n^{-\varepsilon}).
\]
Moreover, for \(p=4\) and odd \(t\),
\(
 f_s(n,4,6s-t+1)
 =\left(\frac{(s)_t}{2}\right)^{1/t}n^{2/t}
 +O(n^{2/t-\varepsilon}).
\)
\end{enumerate}
\end{corollary}

Consider \(p=4\) and \(s=3\). In this case,
\(q_{\rm subpol}=9\), \(q_{\rm lin}=17\), and
\(q_{\rm quad}=18\).
As \(q\) increases from \(13\) to \(18\), the exponent
\(\gamma_3=2/(19-q)\) takes all five exceptional values
in \(\mathcal E_3\), with the single nonexceptional
value \(2/5\) occurring at \(q=14\).
Table~\ref{sharp:tab:example} summarizes the resulting bounds.
For \(q=16\), Corollary~\ref{sharp:cor:coefficients}\textup{(ii)}
with \(t=3\) gives the exact leading coefficient \(3^{1/3}\).

\begin{table}[H]
\centering
\caption{Growth of $f_3(n,4,q)$ for selected values of $q$.}
\label{sharp:tab:example}
\renewcommand{\arraystretch}{1.2}
\begin{tabular}{@{}ccl@{}}
\toprule
$q$ & $\gamma_3=2/(19-q)$ & Conclusion for $f_3(n,4,q)$\\
\midrule
$13$ & $1/3$ & $\Theta(n^{1/3})$\\
$14$ & $2/5$ & $O\bigl(n^{2/5}(\log n)^{-1/5}\bigr)$\\
$15$ & $1/2$ & $\Theta(n^{1/2})$\\
$16$ & $2/3$ & $(3^{1/3}+o(1))n^{2/3}$\\
$17$ & $1$ & $\Theta(n)$\\
$18$ & $2$ & $3\binom n2$\\
\bottomrule
\end{tabular}
\end{table}

The last two rows of Table~\ref{sharp:tab:example} show
that decreasing \(q\) by just one, from \(18\) to \(17\),
reduces \(f_3(n,4,q)\) from \(3\binom n2\) to \(\Theta(n)\).
Interestingly, our next theorem shows that for every \(p\ge8\)
and \(s\ge1\), decreasing \(q\) from \(s\binom p2\) to \(s\binom p2-1\)
reduces \(f_s(n,p,q)\) by exactly one.
 The classical identity \( f\left(n,p,\binom p2-1\right)=\binom n2-1 \quad (p\ge8)\), 
observed by Erd\H{o}s and Gy\'arf\'as~\cite[Section~8]{EG},
is one of its ordinary special cases. 

\medskip
%-----------------------
%Theorem 2
%-----------------------

More generally, how many colors can be saved by allowing
a fixed \emph{deficiency} \(d=s\binom p2-q\)?
Appending \(s-1\) private colors to each edge of an
ordinary \((p,\binom p2-d)\)-coloring gives
\[
 f_s(n,p,s\tbinom p2-d)
 \le (s-1)\tbinom n2+f(n,p,\tbinom p2-d).
\]
Theorem~\ref{thm:coef-quad} shows that equality holds for a range of deficiencies.
It also determines the leading coefficient at the quadratic threshold for every fixed even \(p\ge6\). 

\begin{theorem}\label{thm:coef-quad} 
Let $n\ge p\ge4$ and $s\ge1$ be integers.
\begin{enumerate}[label=\textup{(\roman*)}]
    \item If $d$ is an integer with $0\le d\le\min\{\frac{p-4}{2},\frac{p+6}{4}\}$, then 
\[
 f_s(n,p,s\tbinom{p}{2}-d)=(s-1)\tbinom n2+f(n,p,\tbinom{p}{2}-d).
\]
Moreover, if $d\le (p-4)/4$, then 
\(f_s(n,p,s\tbinom{p}{2}-d)=s\tbinom n2-d\).
In particular, $f_s(n,p,s\tbinom{p}{2}-1)=s\tbinom n2-1$ for $n\ge p\ge8$.

\item For every fixed even $p\ge6$, uniformly over all integers
$s\ge1$,
\[
 f_s(n,p,s\tbinom{p}{2}-p/2+2)
   =s\tbinom n2-c_p n^2+o_p(n^2),\  \text{where}\  \ 
 c_p=\begin{cases}
 1/11,&p\equiv0\pmod4,\\
 1/12,&p\equiv2\pmod4,
 \end{cases}
\]
and so the coefficient of $n^2$ for fixed $s$
is $\frac{s}{2}-c_p$. 
Moreover,
\(
 f_s(n,6,15s-1)=\left(s-\frac16\right)\binom n2+O(n),
\)
where the error term vanishes if $n\equiv1,4\pmod{12}$.
\end{enumerate}
\end{theorem}

The values of \(c_p\) follow from the four-uniform case
of a theorem of Chao, Huang, and Liu~\cite{CHL}.
For \(p=6\), the exact formula in~\eqref{quad:eq:six} extends
the estimates of Bennett, Cushman, and Dudek~\cite{BCDthresholds}.

\medskip

%-----------------------
%Theorem 3
%-----------------------

Recall that \(q_{\rm lin}=s\binom p2-p+3\).
We next bound \(f_s(n,p,q_{\rm lin})/n\) and determine
its limit for \(p=4\).

\begin{theorem}\label{thm:coef-lin}
For all fixed integers \(p\ge5\) and \(s\ge1\), there exists
\(\varepsilon_{p,s}>0\) such that
\[
 \left(s-\frac15\right)n-O_{p,s}(1)
 \le f_s(n,p,q_{\rm lin})
 \le sn+O_{p,s}(n^{1-\varepsilon_{p,s}}).
\]
Consequently, for every fixed \(p\ge5\),
\[
 \lim_{s\to\infty}\liminf_{n\to\infty}
 \frac{f_s(n,p,q_{\rm lin})}{sn}
 =
 \lim_{s\to\infty}\limsup_{n\to\infty}
 \frac{f_s(n,p,q_{\rm lin})}{sn}=1.
\]
For \(p=4\) and every fixed integer \(s\ge1\),
\[
 f_s(n,4,6s-1)=\left(s-\frac16\right)n+o_s(n).
\]
Moreover, \(f_2(n,4,11)=(\frac{11}{6}+o(1))n\).
\end{theorem}

For \(p\ge5\), we bound the number of repetitions on incident
edges by reducing the problem to a Brown--Erd\H{o}s--S\'os
problem for triples. The upper bounds of Chao, Huang, and
Liu~\cite[Theorems~2.3 and~2.4]{CHL} then yield the lower
bound with coefficient \(s-1/5\) for both parities of \(p\).
For \(s=1\) and \(p\ge6\), the coefficient \(4/5\)
improves on \((3p-7)/(4p-10)\) in the general lower bound
of Bennett, Cushman, and Dudek~\cite[Theorem~2]{BCDthresholds}.
In the ordinary case, the same coefficient also follows by
combining their Theorem~6 with the above bounds of Chao,
Huang, and Liu. 
For $s=1$ and $p=5$, the lower bound of Gomez-Leos, Heath,
Parker, Schwieder, and Zerbib~\cite{GHPSZ} and the matching
asymptotic upper bound of Bennett, Cushman, and Dudek~\cite{BCD58}
give $f(n,5,8)=(6/7+o(1))n$.

For \(p=4\) and \(s=1\), Bennett, Cushman, Dudek, and
Pra\l{}at~\cite{BCDP} determined the coefficient \(5/6\).
Joos and Mubayi~\cite{JM} gave a second proof.
Superposing \(s\) ordinary \((4,5)\)-colorings on disjoint
palettes guarantees only \(5s\) colors on each four-set,
fewer than \(6s-1\) when \(s\ge2\). We adapt the triangle
construction of Joos and Mubayi to place one repetition on
each triple of a Steiner triple system while keeping every
four-set within its allowance of one repetition.

\medskip

%-----------------------
%Theorem 4
%-----------------------

We finally let the label size grow. In this setting $q$ denotes
an integer between $1$ and $\binom{p}{2}$, and the required union size is $sq$. 
Every admissible coloring uses at least $sq$ colors.
For an upper bound, replace each color of an optimal
ordinary $(p,q)$-coloring by a set of $s$ colors, using
pairwise disjoint sets. Thus
\[
 q\le\frac{f_s(n,p,sq)}s\le f(n,p,q)
 \qquad(1\le q\le \tbinom{p}{2}).
\]
For fixed $n,p,q$, combining colorings on disjoint palettes
also gives
\[
 f_{s+t}(n,p,(s+t)q)
 \le f_s(n,p,sq)+f_t(n,p,tq).
\]
Hence, by Fekete's lemma~\cite{Fekete}, 
\begin{equation}\label{frac:eq:fekete}
 \lim_{s\to\infty}\frac{f_s(n,p,sq)}s
 =\inf_{s\ge1}\frac{f_s(n,p,sq)}s.
\end{equation}
We show that this limit is positive and use it to approximate \(f_s(n,p,sq)/s\). 
The \emph{support} of a color is the set of edges whose
labels contain it. To identify the limit, we assign a
nonnegative weight to each possible nonempty support.

Let $\mathcal F=2^{E(K_n)}\setminus\{\varnothing\}$. 
We identify \(V(K_n)\) with \([n]\) and write \(E(U)=E(K_n[U])\) for \(U\subseteq[n]\).
For real $1\le\lambda\le \binom p2$, define $\Phi(n,p,\lambda)$ by the following linear program.

\begin{equation}\label{frac:eq:relaxation}
\begin{split}
 \Phi(n,p,\lambda)=\min\ &\sum_{F\in\mathcal F}x_F\\
 \text{subject to }&
 \sum_{F\ni e}x_F=1\quad(e\in E(K_n)),\\
 &\sum_{F:F\cap E(P)\ne\varnothing}x_F
       \ge\lambda
       \quad\left(P\in\binom{[n]}p\right),\\
 &x_F\ge0\quad(F\in\mathcal F).
\end{split}
\end{equation}
Weight one on each singleton support is feasible.
Moreover, $x_F\le1$ for every nonempty $F$, by an edge
equation with $e\in F$. The feasible region is therefore
nonempty and compact, and the minimum is attained.

\begin{theorem}
\label{thm:f_s/s}
Fix an integer \(p\ge3\).
\begin{enumerate}[label=\textup{(\roman*)}]

\item For fixed integers \(n\ge p\) and
\(1\le q\le\binom p2\), the value \(\Phi(n,p,q)\)
is rational, and
\[
 \lim_{s\to\infty}\frac{f_s(n,p,sq)}s
 =\Phi(n,p,q).
\]
Moreover, there exist positive integers \(d\) and \(s_0\)
such that \(f_s(n,p,sq)=s\Phi(n,p,q)\) for every
positive multiple \(s\) of \(d\), and
\[
 f_{s+d}\bigl(n,p,(s+d)q\bigr)
 =f_s(n,p,sq)+d\Phi(n,p,q)
 \qquad(s\ge s_0).
\]

\item Fix a real number \(1\le\lambda<\binom p2\).
There exist constants \(C_0,C_1>0\), depending only
on \(p,\lambda\), such that for every \(n\ge p\)
and every integer \(s\ge C_0\log(2n)\),
\[
 0\le
 \frac{f_s(n,p,\lceil s\lambda\rceil)}s
 -\Phi(n,p,\lambda)
 \le C_1\sqrt{\frac{\log(2n)}s}.
\]

\end{enumerate}
\end{theorem}

For fixed \(n,p,q\), part~\textup{(i)} shows that the
difference \(f_s(n,p,sq)-s\Phi(n,p,q)\) is eventually
periodic in \(s\).
The period \(d\), however, may depend on \(n\).
Part~\textup{(ii)} gives a uniform estimate for the
rounding error when \(n\) is allowed to grow with \(s\).
In particular, for fixed \(p\) and
\(1\le\lambda<\binom p2\), if \(s/\log n\to\infty\), then
\[
 \frac{f_s(n,p,\lceil s\lambda\rceil)}s
 -\Phi(n,p,\lambda)=o(1).
\]

\medskip

The fractional value can be strictly smaller than the ordinary one.
Example~\ref{ex:seven-vertex} gives
\[
 \Phi(7,4,5)=\frac{91}{15}<7=f(7,4,5),
 \qquad f_{15}(7,4,75)=91. 
\]
Here \(15\) is both the smallest label size attaining the
fractional optimum and the least positive step in the eventual
affine recurrence. For \(s\equiv14\pmod{15}\) we prove the
strict improvement
\[
 f_s(7,4,5s)\ge\left\lceil\frac{91s}{15}\right\rceil+1.
\]

\paragraph{Organization and notation.} 
In Section~\ref{sharp:sec:log-improvement}, we prove
Theorem~\ref{sharp:thm:log-dichotomy} and
Corollaries~\ref{sharp:cor:thresholds} and~\ref{sharp:cor:coefficients}.
The proofs of Theorems~\ref{thm:coef-quad}
and~\ref{thm:coef-lin} are given in Sections~\ref{sec:quad}
and~\ref{sec:linear-proof}, respectively.
In Section~\ref{sec:LP}, we prove Theorem~\ref{thm:f_s/s}
and present the seven-vertex example.
Throughout the paper, we write \(Q=\binom p2\).

%-----------------------
%Proof of Theorem 1 and its corollaries
%-----------------------

\section{Proofs of Theorem~\ref{sharp:thm:log-dichotomy} and its corollaries}
\label{sharp:sec:log-improvement}

For the upper bounds of Theorem~\ref{sharp:thm:log-dichotomy},
we use the following special case of the matching theorem of
Delcourt and Postle. Given a hypergraph \(\mathcal H\), let
\(\Delta_{k,\ell}(\mathcal H)\) be the maximum number of \(k\)-edges
containing a given \(\ell\)-set of vertices, and write
\(\Delta_k(\mathcal H)=\Delta_{k,1}(\mathcal H)\).

\begin{dpmatching}[Delcourt and Postle~\cite{DPmatching}]
\label{lemma:DP-criterion}
For all integers \(u\ge2\) and \(g\ge3\) and every real
\(\beta\in(0,1)\), there exist \(\eta>0\) and \(D_0\) such that
the following holds for every integer \(D\ge D_0\).
Let \(G\) be a hypergraph with vertex partition \(A\cup B\) in which
every edge has size at most \(u\) and meets \(A\) in exactly one vertex.
Let \(\mathcal H\) be a hypergraph on \(E(G)\) whose edges are
matchings in \(G\) of size between \(3\) and \(g\).
Suppose that every pair of distinct vertices of \(G\) lies in at most
\(D^{1-\beta}\) edges and that
\[
 \min_{a\in A}d_G(a)\ge (1+D^{-\eta})D,
 \qquad
 \max_{z\in B}d_G(z)\le D.
\]
Suppose further that
\[
 \begin{aligned}
 \Delta_k(\mathcal H)&\le\eta D^{k-1}\log D
      &&(3\le k\le g),\\
 \Delta_{k,\ell}(\mathcal H)&\le D^{k-\ell-\beta}
      &&(2\le\ell<k\le g).
 \end{aligned}
\]
Then \(G\) has a matching \(M\) that covers \(A\) and contains no
edge of \(\mathcal H\) as a subset.
\end{dpmatching}

Such a matching is called an \(\mathcal H\)-avoiding
\(A\)-perfect matching. In the general statement of Theorem~1.16
of~\cite{DPmatching}, two additional hypotheses concern the maximum
\(2\)-codegree of \(G\) with \(\mathcal H\) and the maximum common
\(2\)-degree of \(\mathcal H\). Both quantities are zero here because
\(\mathcal H\) has no edges of size two.

Fix \(p,s,q\) as in Theorem~\ref{sharp:thm:log-dichotomy}.
For a set \(F\) of edges of \(K_n\) with labels \(S_e\), define its
\emph{repetition count} by
\[
 \rho(F)=s|F|-\left|\bigcup_{e\in F}S_e\right|.
\]
A color \(\alpha\) occurring on \(a\ge1\) edges of \(F\)
contributes \(a-1\) to \(\rho(F)\). In particular, \(\rho\)
is nondecreasing under inclusion. Since \(b=sQ-q+1\),
a coloring is admissible precisely when
\[
 \rho(E(P))\le b-1\qquad\text{for every }P\in\binom{[n]}p.
\]

\subsection{Upper bounds in Theorem~\ref{sharp:thm:log-dichotomy}}

We will construct an admissible coloring for all sufficiently large \(n\) using a palette of size 
\begin{equation}\label{sharp:eq:palette-log-choice}
 r=\begin{dcases}
 \left\lceil Cn^{\gamma_s}(\log n)^{-1/b}\right\rceil,
     &\gamma_s\notin\mathcal E_s,\\
 \left\lceil(1+n^{-\varepsilon})
              (s)_t^{1/t}n^{1/t}\right\rceil,
     &\gamma_s=1/t,\quad 1\le t\le s,\\
 \left\lceil(1+n^{-\varepsilon})
              ((s)_t/2)^{1/t}n^{2/t}\right\rceil,
     &\gamma_s=2/t,\quad 1\le t\le s,\quad t\text{ odd}.
 \end{dcases}
\end{equation}
We choose \(C\ge1\) sufficiently large and
\(\varepsilon>0\) sufficiently small, both depending only
on \(p,s,q\). For even \(t\), the exponent \(2/t=1/(t/2)\)
is covered by the second case. For \(3\le j\le\max\{p,4\}\), set
\[
 h_j=\left\lceil\frac{b(j-2)}{p-2}\right\rceil
     =\left\lceil\frac{j-2}{\gamma_s}\right\rceil.
\]
We will forbid \(h_j\) or more repetitions on any set of edges spanning \(j\) vertices, for \(3\le j\le p\).
Since \(h_p=b\), this ensures admissibility. The additional restrictions for \(j<p\) will allow us
to control the codegrees of \(\mathcal H\).

Define a hypergraph \(G\) with vertex partition \(A\cup B\), where \(A=E(K_n)\)
and \(B\) is the disjoint union of the sets
\[
 Z=\{z_{e,S}:e\in E(K_n),\ S\in\tbinom{[r]}s\},\quad
 \mathcal V =\{(v,T):v\in[n],\ T\in\tbinom{[r]}{h_3}\},\quad
\mathcal U =\tbinom{[r]}{h_4}.
\]
Omit \(\mathcal V\) if \(h_3>s\) and $\mathcal U$ if \(h_4>s\).
For each \(e=xy\in E(K_n)\) and \(S\in\binom{[r]}s\), include in \(G\)
the edge
\[
 g(e,S)=\{e,z_{e,S}\}
 \cup\{(v,T):v\in\{x,y\},\ T\in\tbinom S{h_3}\}
 \cup\tbinom S{h_4}.
\]
The private vertex \(z_{e,S}\) distinguishes the choices of
\(S\) for a fixed \(e\) even when both \(\mathcal V\) and
\(\mathcal U\) are omitted.

A matching \(M\) in \(G\) assigns the label \(S\) to \(e\) whenever
\(g(e,S)\in M\). This assignment is well defined, since distinct
edges of \(M\) contain distinct vertices of \(A\). Thus, if \(M\)
covers \(A\), then it induces an \(s\)-set coloring
\(\psi:E(K_n)\to\binom{[r]}s\).
Moreover, the labels of any two adjacent edges of \(K_n\) have
fewer than \(h_3\) colors in common. Otherwise, the corresponding
edges of \(M\) would share a vertex \((v,T)\), where \(v\) is
their common endpoint in \(K_n\) and \(T\) is an \(h_3\)-subset
of their common colors. Similarly, the labels of any two distinct
edges of \(K_n\) have fewer than \(h_4\) colors in common, since
otherwise the corresponding edges of \(M\) would share a vertex
\(U\in\mathcal U\).

For a matching \(M\) in \(G\), let \(j(M)\) denote the number of
vertices of \(K_n\) spanned by the original edges labeled by \(M\),
and let \(\rho(M)\) denote the repetition count of those edges
with the labels specified by \(M\). Thus
\[
 j(M)=\left|\bigcup_{g(e,S)\in M}\ e\right|
 \qquad\text{and}\qquad
 \rho(M)=s|M|-\left|\bigcup_{g(e,S)\in M}S\right|.
\]
It suffices to show that \(G\) contains a matching \(M\) covering
\(A\) such that
\[
 \rho(J)<h_{j(J)}
 \qquad\text{for every } J\subseteq M
 \text{ with }3\le j(J)\le p.
\]
Indeed, since \(h_p=b\), the resulting \(s\)-set coloring has
at most \(b-1\) repetitions on every copy of \(K_p\) and is
therefore admissible.

Define the \emph{obstruction hypergraph} \(\mathcal H\) on
\(E(G)\) whose edges are the inclusion-minimal matchings \(M'\)
in \(G\) satisfying
\begin{equation}\label{sharp:eq:log-bad}
 3\le j(M')\le p
 \qquad\text{and}\qquad
 \rho(M')\ge h_{j(M')}.
\end{equation}
Every edge of \(\mathcal H\) has size at most \(Q\), since the
corresponding original edges are distinct and span at most
\(p\) vertices. By the preceding observations, every edge of
\(\mathcal H\) has size at least three. Thus, it suffices to
find an \(\mathcal H\)-avoiding matching \(M\) in \(G\) that
covers \(A\), since no submatching of \(M\) satisfies
\eqref{sharp:eq:log-bad}. To this end, we verify the hypotheses
of Theorem~\ref{lemma:DP-criterion}.

\paragraph{(1) Degrees in \(G\).}
Every edge of \(G\) meets \(A\) exactly once and has size
\(u=2+2\binom{s}{h_3}+\binom{s}{h_4}\), where \(\binom{s}{h}=0\)
for \(h>s\). Take \(g=Q\) and \(\beta=1/(4s(p-2))\).
The constants \(\eta,D_0\) in Theorem~\ref{lemma:DP-criterion}
are now fixed independently of \(C\) and \(\varepsilon\).

Every vertex in \(A\) has degree \(D_A=\binom rs\), and every vertex
in \(Z\) has degree one. The remaining degrees, when the corresponding
parts are present, satisfy
\begin{equation}\label{sharp:eq:resource-ratios}
 \frac{d_G((v,T))}{D_A}
   =(n-1)\frac{(s)_{h_3}}{(r)_{h_3}},
 \qquad
 \frac{d_G(U)}{D_A}
   =\binom n2\frac{(s)_{h_4}}{(r)_{h_4}}.
\end{equation}
Indeed, for a fixed \(h\)-set of colors the fraction of labels
containing it is \(\binom{r-h}{s-h}/\binom rs=(s)_h/(r)_h\).

If \(\gamma_s\notin\mathcal E_s\), then
\(\gamma_s h_3>1\) whenever \(h_3\le s\), and
\(\gamma_s h_4>2\) whenever \(h_4\le s\).
Equality in either relation would give an exceptional
exponent. Thus each ratio in
\eqref{sharp:eq:resource-ratios} is \(o(1)\), even
with the logarithmic reduction in \(r\).
In this case we take \(D=\lfloor D_A/2\rfloor\). 

If \(\gamma_s\in\mathcal E_s\), we set \( D=\max_{z\in B}d_G(z) \) 
and choose \( 0<\varepsilon<\min\{1/t,s\gamma_s\eta\}\). 
In the two exceptional cases below, we show that \(D\sim D_A\)
and estimate the gap between these degrees. 

If \(\gamma_s=1/t\), then \(h_3=t\) and \(h_4=2t\).
The first ratio in~\eqref{sharp:eq:resource-ratios}
tends to one, whereas the second, when \(2t\le s\), tends to
\[
 \frac{(s)_{2t}}{2(s)_t^2}<\frac12.
\]
Thus the maximum degree on \(B\) is attained at a vertex of \(\mathcal V\) for large \(n\).

If \(\gamma_s=2/t\) with \(t\) odd, then
\(h_3=(t+1)/2\) and \(h_4=t\).
The first ratio in~\eqref{sharp:eq:resource-ratios}
is \(O(n^{-1/t})\), whereas the second tends to one.
Thus the maximum degree on \(B\) is attained at a
vertex of \(\mathcal U\) for large \(n\).

Consequently, for all sufficiently large \(n\),
\[
 \frac{D_A}{D}=
 \begin{cases}
  \displaystyle\frac{(r)_t}{(n-1)(s)_t},
     &\gamma_s=1/t,\\[6pt]
  \displaystyle\frac{(r)_t}{\binom n2(s)_t},
     &\gamma_s=2/t,\quad t\text{ odd}.
 \end{cases}
\]
Substituting~\eqref{sharp:eq:palette-log-choice} and
using \((r)_t=r^t(1+O(1/r))\), we obtain in both cases
\[ \frac{D_A}{D} =(1+n^{-\varepsilon})^t \left(1+O\left(\frac1n+\frac1r\right)\right)=1+tn^{-\varepsilon}+o(n^{-\varepsilon}),\]
where the last equality follows from
\(\varepsilon<1/t\le\gamma_s\).
Moreover, since \(D=\Theta(n^{s\gamma_s})\) and
\(\varepsilon<s\gamma_s\eta\), we have \( D^{-\eta}=o(n^{-\varepsilon})\). 
Hence \(D_A\ge(1+D^{-\eta})D\) for all sufficiently
large \(n\).

In all cases, \(D=\Theta(r^s)\to\infty\), and for
all sufficiently large \(n\),
\[
 D\ge D_0,\qquad
 \min_{a\in A}d_G(a)=D_A\ge(1+D^{-\eta})D,
 \qquad
 \max_{z\in B}d_G(z)\le D.
\]

\paragraph{(2) Pair codegrees in \(G\).}
For distinct vertices \(x,y\) of \(G\), let \(d_G(x,y)\) count
the edges containing both. We claim that
\begin{equation}\label{sharp:eq:resource-codegrees}
 d_G(x,y)=O\!\left(D\left(\frac1n+\frac1r\right)\right).
\end{equation}
A pair meeting \(Z\) has codegree at most one, and a pair in \(A\)
has codegree zero. For a vertex \(e\in A\), requiring a second vertex
in \(\mathcal V\cup\mathcal U\) prescribes at least one color,
leaving at most \(\binom{r-1}{s-1}=sD_A/r\) choices.

Now suppose \(x,y\in\mathcal V\cup\mathcal U\). If their
prescribed color sets differ, we may assume that \(y\)
prescribes a color \(\alpha\) not prescribed by \(x\).
If \(x\) prescribes \(h\) colors, the fraction of its incident
edges whose labels contain \(\alpha\) is
\((s-h)/(r-h)=O(1/r)\). Hence \(d_G(x,y)=O(D/r)\).

If the prescribed sets coincide, two
distinct vertices of \(\mathcal V\) specify different endpoints,
so at most \(1/(n-1)\) of the choices at the first are possible
at the second. For a pair in \(\mathcal U\times\mathcal V\),
the specified endpoint leaves only \(n-1\) of the \(\binom n2\)
original edges available at the vertex of \(\mathcal U\).
Two distinct vertices of \(\mathcal U\) cannot specify the same
set. This proves \eqref{sharp:eq:resource-codegrees}.

By \eqref{sharp:eq:palette-log-choice},
\[
 \log D=s\gamma_s\log n+O(\log\log n),
 \qquad \beta s\gamma_s=\frac1{4b}.
\]
Since \(\gamma_s\ge1/b\) and \(b\ge1\), we have
\(1/n+1/r=o(D^{-\beta})\). Thus every pair codegree is
\(o(D^{1-\beta})\).

\paragraph{(3) Degrees in \(\mathcal H\).}
Fix \(g(e,S)\in E(G)\). Consider an \(i\)-edge of \(\mathcal H\)
containing \(g(e,S)\) whose original edges span \(j\) vertices.
There are \(O(n^{j-2})\) ways to choose the remaining vertices
and, once they are chosen, at most \(2^Q\) choices for the original
edge set. By \eqref{sharp:eq:log-bad}, the labels use at most
\(si-h_j\) colors in all, hence at most \(s(i-1)-h_j\) outside
\(S\). Once these new colors are chosen, there are only boundedly
many assignments of labels, since \(i\le Q\) and \(s\) is fixed.
Here and below, a negative upper bound on the number of new colors
means that no such configuration exists. We obtain
\begin{equation}\label{sharp:eq:log-degree}
 \Delta_i(\mathcal H)
 \le K_0 r^{s(i-1)}
       \sum_{j=3}^p\frac{n^{j-2}}{r^{h_j}}
 \qquad(3\le i\le Q),
\end{equation}
where \(K_0\) depends only on \(p,s,q\).

At an exceptional exponent, \(r=\Theta(n^{\gamma_s})\) and
\(\gamma_s h_j\ge j-2\). Thus every summand is \(O(1)\), giving
\(\Delta_i(\mathcal H)=O(D^{i-1})\).
In the nonexceptional case, a summand with \(\gamma_s h_j>j-2\)
is \(o(1)\). If equality holds and \(j<p\), then
\(h_j/b=(j-2)/(p-2)<1\), so the summand is
\(O((\log n)^{h_j/b})=o(\log n)\).
The term with \(j=p\) is at most \(C^{-b}\log n\).
Since \(D=\lfloor D_A/2\rfloor\) in this case, the ratio \(r^s/D\)
is bounded independently of \(C\) for large \(n\). Hence
\[
 \frac{\Delta_i(\mathcal H)}{D^{i-1}}
 \le K_1 C^{-b}\log n+o(\log n)
 \qquad(3\le i\le Q)
\]
for some \(K_1=K_1(p,s,q)\).
Choose \(C\) with \(K_1C^{-b}<\eta s\gamma_s/2\).
As \(\log D\sim s\gamma_s\log n\), in all cases we have
\(\Delta_i(\mathcal H)\le\eta D^{i-1}\log D\) for large \(n\).

\paragraph{(4) Codegrees in \(\mathcal H\).}
Fix \(2\le\ell<k\le Q\) and an \(\ell\)-set \(L\subseteq E(G)\).
We need only consider \(L\) contained in some \(k\)-edge \(M\)
of \(\mathcal H\). Write \(j'=j(L)\) and \(j=j(M)\), so
\(3\le j'\le j\le p\). The key use of minimality is that
\(\rho(L)\le h_{j'}-1\), whereas \(\rho(M)\ge h_j\).
Consequently,
\[
 \rho(M)-\rho(L)\ge h_j-h_{j'}+1.
\]
Since \(h_j\ge b(j-2)/(p-2)\) and \(h_{j'}-1<b(j'-2)/(p-2)\),
the integer \((p-2)(h_j-h_{j'}+1)\) strictly exceeds \(b(j-j')\).
Thus
\begin{equation}\label{sharp:eq:integer-slack}
 h_j-h_{j'}+1\ge\frac{b(j-j')+1}{p-2}.
\end{equation}
There are \(O(n^{j-j'})\) choices for the additional original
vertices. The number of colors in \(M\) that do not occur in \(L\)
is
\[
 s(k-\ell)-\bigl(\rho(M)-\rho(L)\bigr)
 \le s(k-\ell)-(h_j-h_{j'}+1).
\]
Counting the choices of colors and labels as in
\eqref{sharp:eq:log-degree} and using \(D=\Theta(r^s)\), we obtain
\[
 \frac{\Delta_{k,\ell}(\mathcal H)}{D^{k-\ell}}
 \le K_2\sum_{3\le j'\le j\le p}
        \frac{n^{j-j'}}{r^{h_j-h_{j'}+1}}
 =O\!\left(n^{-1/b}(\log n)^{O(1)}\right)
 =o(D^{-\beta}).
\]
Indeed, \eqref{sharp:eq:integer-slack} gives
\(\gamma_s(h_j-h_{j'}+1)\ge j-j'+1/b\), and
\(\beta s\gamma_s=1/(4b)\). This verifies the last hypothesis of
Theorem~\ref{lemma:DP-criterion}. The resulting matching gives
\(f_s(n,p,q)\le r\), proving part~\textup{(i)} and the upper bound
in part~\textup{(ii)} of Theorem~\ref{sharp:thm:log-dichotomy}.

\subsection{Lower bounds in Theorem~\ref{sharp:thm:log-dichotomy}}

Consider an admissible \(s\)-set coloring of \(K_n\) with palette
\([r]\). We show that \(r=\Omega_{p,s,q}(n^{\gamma_s})\) whenever
\(\gamma_s\in\mathcal E_s\).

For \(1\le t\le s\) and \(T\in\binom{[r]}t\), let \(G_T\) be
the spanning subgraph of \(K_n\) consisting of all edges \(e\)
such that \(T\subseteq S_e\). Double counting the pairs
\((e,T)\) with \(T\subseteq S_e\) gives
\begin{equation}\label{sharp:eq:common-count}
 \sum_{T\in\binom{[r]}t}e(G_T)=\binom st\binom n2.
\end{equation}
Since the labels of all edges of \(G_T\) contain \(T\),
any \(a\ge1\) edges of \(G_T\) contribute at least \(t(a-1)\)
repetitions. To exploit this observation in the case
\(\gamma_s=1/t\), we first establish the following claim.

\begin{claim}\label{claim:sparse}
Let \(F\) be a graph on \(n\ge p\) vertices. If every
\(p\)-vertex set of \(F\) spans at most \(p-2\) edges, then
\begin{equation}\label{sharp:eq:sparse-support}
 e(F)\le\frac{p-2}{p-1}n+p-2.
\end{equation}
\end{claim}

\begin{proof}
Every component of \(F\) has at most \(p-1\) vertices, since
otherwise it would contain a tree on \(p\) vertices and hence
a \(p\)-vertex set spanning at least \(p-1\) edges.

We next show that the components containing a cycle together
have fewer than \(p\) vertices. Suppose otherwise, and list
these components as \(F_1,\ldots,F_\ell\). Let \(i\) be the
smallest index such that \( \sum_{j=1}^{i}|V(F_j)|\ge p \), 
and put \(k=\sum_{j=1}^{i-1}|V(F_j)|\).
By the minimality of \(i\), we have \(1\le p-k\le |V(F_i)|\).
Since \(F_i\) is connected, it contains a tree \(T\)
on \(p-k\) vertices. Each of the first \(i-1\)
components contains a cycle and hence has at least
as many edges as vertices. Consequently,
\(\bigcup_{j=1}^{i-1}F_j\cup T\) has exactly \(p\) vertices and spans at least 
\( \sum_{j=1}^{i-1}e(F_j)+e(T) \ge k+(p-k-1)=p-1 \) edges, a contradiction.

Since \(n\ge p\), the union of the vertex sets of all
components containing a cycle can be extended to a
\(p\)-vertex set. By hypothesis, these components therefore
have at most \(p-2\) edges in total. Each remaining component
is a tree of order \(a\le p-1\) and hence has \( a-1\le\frac{p-2}{p-1}a \) edges. 
Summing over all components yields \( e(F)\le\frac{p-2}{p-1}n+p-2 \), as desired.
\end{proof}

\paragraph{The case \(\gamma_s=1/t\).}
Here \(b=t(p-2)\). If a \(p\)-set spanned \(p-1\) or more edges
of \(G_T\), it would have at least \(b\) repetitions.
Claim~\ref{claim:sparse} and \eqref{sharp:eq:common-count} give
\[
 \binom st\binom n2
 \le\binom rt\left(\frac{p-2}{p-1}n+ p-2\right).
\]
Using \(\binom rt\le r^t/t!\) and
\(\binom st=(s)_t/t!\), we obtain
\begin{equation}\label{sharp:eq:lower-reciprocal}
 r^t\ge
 \frac{(p-1)(s)_t}{2(p-2)}
 \frac{n(n-1)}{n+p-1}.
\end{equation}

\paragraph{The case \(\gamma_s=2/t\) with \(t\) odd.}
Since \(2b=t(p-2)\) and \(t\) is odd, \(p\) is even.
Any \(p/2\) edges of \(G_T\) have at most \(p\) endpoints, so they
would lie in a \(p\)-set and contribute at least \(t(p/2-1)=b\)
repetitions. Thus \(e(G_T)\le(p-2)/2\) for every \(T\).
By \eqref{sharp:eq:common-count},
\[
 \binom st\binom n2\le\binom rt\frac{p-2}{2},
\]
and the same binomial estimates yield
\begin{equation}\label{sharp:eq:lower-odd}
 r^t\ge\frac{(s)_t}{p-2}n(n-1).
\end{equation}
Taking \(t\)-th roots in \eqref{sharp:eq:lower-reciprocal}
and \eqref{sharp:eq:lower-odd} proves the required lower bounds
and completes the proof of Theorem~\ref{sharp:thm:log-dichotomy}.

\subsection{Proof of Corollary~\ref{sharp:cor:thresholds}}
\label{sec:thresholds}

For part~\textup{(i)}, we use the theorem of Conlon, Fox,
Lee, and Sudakov~\cite{CFLS} that \(f(n,p,p-1)=n^{o(1)}\)
for fixed \(p\ge4\).
Replacing each ordinary color by its own set of \(s\) colors gives
\[
 f_s(n,p,s(p-1))\le s f(n,p,p-1)=n^{o(1)}.
\]
Conversely, if a \(K_p\) receives at least \(s(p-1)+1\) colors,
then at least \(p\) distinct labels occur on it. Viewing the labels
as ordinary colors, we obtain
\[
 f(n,p,p)\le\binom rs\le r^s
\]
for every admissible coloring with palette \([r]\).
The lower bound \(f(n,p,p)=\Omega(n^{1/(p-2)})\) of Erd\H{o}s
and Gy\'arf\'as~\cite{EG} proves part~\textup{(i)}.

At \(q=s(p-1)+1\) we have
\(b=s(p-1)(p-2)/2\) and \(\gamma_s=2/[s(p-1)]<1/s\).
Thus \(\gamma_s\notin\mathcal E_s\), and
Theorem~\ref{sharp:thm:log-dichotomy} gives
\begin{equation}\label{sharp:eq:first-poly-upper}
 f_s(n,p,s(p-1)+1)=
 O_{p,s}\!\left(\frac{n^{2/[s(p-1)]}}
 {(\log n)^{2/[s(p-1)(p-2)]}}\right).
\end{equation}

\medskip\noindent
\textit{The exceptional exponents.}
For the rest of this section, put
\[
 q(x)=sQ+1-\frac{p-2}{x}
 \qquad(x>0).
\]
For \(x=1/t\) as in part~\textup{(ii)} or
\(x=2/t\) as in part~\textup{(iv)}, \(q(x)\)
is an integer and gives \(b=(p-2)/x\).
By Theorem~\ref{sharp:thm:log-dichotomy},
\(f_s(n,p,q(x))=\Theta(n^x)\).
Decreasing the requirement by one increases \(b\) by one, so
\[
 f_s(n,p,q(x)-1)
 =O\!\left(n^{(p-2)/((p-2)/x+1)}\right)
 =o(n^x).
\]
This proves both parts, including part~\textup{(ii)} for \(p=3\).

\medskip\noindent
\textit{The quadratic threshold.}
Put \(p_1=\lfloor p/2\rfloor\) and \(q_*=sQ-p_1+2\).
At this requirement each \(p\)-set allows at most \(p_1-2\)
repetitions. If a color \(\alpha\) occurred on \(p_1\) edges,
their at most \(2p_1\le p\) endpoints would lie in some \(p\)-set,
giving at least \(p_1-1\) repetitions of \(\alpha\) there.
Thus each color occurs at most \(p_1-1\) times. Counting all
\(s\binom{n}{2}\) color occurrences gives
\[
 \frac{s}{p_1-1}\binom{n}{2}\le f_s(n,p,q_*)\le s\binom{n}{2}.
\]
At \(q_*-1\) the exponent is \((p-2)/p_1<2\), so
Theorem~\ref{sharp:thm:log-dichotomy} gives \(f_s(n,p,q_*-1)=o(n^2)\).
This proves part~\textup{(iii)} for both parities of \(p\).
The formulas in \eqref{eq:threshold-values} now follow by monotonicity
in \(q\), taking \(t=1\) in part~\textup{(ii)} for the linear threshold.

\subsection{Proof of Corollary~\ref{sharp:cor:coefficients}}

The requirements in parts~\textup{(i)} and~\textup{(ii)}
give \(b=t(p-2)\) and \(b=t(p-2)/2\), respectively.
Thus the corresponding exponents are \(1/t\) and \(2/t\).

For the lower bounds, divide~\eqref{sharp:eq:lower-reciprocal}
by \(n\) and~\eqref{sharp:eq:lower-odd} by \(n^2\).
The right-hand sides become
\[
 \frac{(p-1)(s)_t}{2(p-2)}\frac{n-1}{n+p-1}
 \qquad\text{and}\qquad
 \frac{(s)_t}{p-2}\frac{n-1}{n},
\]
respectively. The last factor in each expression is
\(1+O(n^{-1})\), so taking \(t\)-th roots gives the
stated lower bounds.

For the upper bounds, the second and third palette sizes
in~\eqref{sharp:eq:palette-log-choice} give
\begin{align*}
 \frac{f_s(n,p,q(1/t))}{n^{1/t}}
 &\le (s)_t^{1/t}(1+n^{-\varepsilon})+n^{-1/t},\\
 \frac{f_s(n,p,q(2/t))}{n^{2/t}}
 &\le \left(\frac{(s)_t}{2}\right)^{1/t}
       (1+n^{-\varepsilon})+n^{-2/t},
\end{align*}
where the second inequality assumes that \(p\) is even
and \(t\) is odd. When both parts apply, we take the
smaller of the two exponents \(\varepsilon\).
Since \(\varepsilon<1/t\), both rounding errors are
\(o(n^{-\varepsilon})\), proving the upper bounds.

The leading coefficients agree for \(p=3\) in
part~\textup{(i)} and for \(p=4\) in part~\textup{(ii)}.
The two asymptotic formulas follow.

%======================================
%Proof of Theorem 2
%======================================

\section{Proof of Theorem~\ref{thm:coef-quad} }
\label{sec:quad}

For integers \(n\ge p\ge u\ge2\) and \(k\ge1\), let
\(F^{(u)}(n;p,k)\) denote the Brown--Erd\H{o}s--S\'os extremal
number~\cite{BES}, the maximum size of a family of distinct
\(u\)-subsets of \([n]\) in which any \(k\) members have union
of size at least \(p+1\). Equivalently, each \(p\)-set contains
at most \(k-1\) members. 

If \(p\ge uk\), any \(k\) $u$-sets have union of size at most
\(uk\le p\), whereas any \(k-1\) distinct $u$-sets satisfy the
union condition vacuously. Thus \(F^{(u)}(n;p,k)=k-1\).  

We will show that,  for every integer \(d\ge0\), if  \( p\ge\max\{2d+4,4d-6\}\)
then
\begin{equation}\label{quad:eq:saving}
 f_s(n,p,sQ-d)=s\tbinom{n}{2}-F^{(4)}(n;p,d+1).
\end{equation}
Assuming~\eqref{quad:eq:saving}, we deduce part~\textup{(i)}
as follows. Taking \(s=1\) gives
\(F^{(4)}(n;p,d+1)=\tbinom{n}{2}-f(n,p,Q-d)\), and substituting back yields
\[
 f_s(n,p,sQ-d)=(s-1)\binom{n}{2}+f(n,p,Q-d).
\]
If \(p\ge4d+4\), then \(F^{(4)}(n;p,d+1)=d\), so 
\(f_s(n,p,sQ-d)=s\binom{n}{2}-d\). Taking \(d=1\) gives
\(f_s(n,p,sQ-1)=s\binom{n}{2}-1\) for \(p\ge8\).

\subsection{Proof of \texorpdfstring{\eqref{quad:eq:saving}}{the identity}}

Suppose first that \(d=0\). In this case, \(f_s(n,p,sQ)=s\binom{n}{2}\),
since any two distinct edges of \(K_n\) lie in a common copy of \(K_p\)
and must therefore receive disjoint color sets. Moreover, since
\(p\ge4\), every \(4\)-set is contained in a \(p\)-set, and hence
\(F^{(4)}(n;p,1)=0\). Thus~\eqref{quad:eq:saving} holds.
For the rest of this subsection, assume \(d\ge1\). 

\paragraph{The lower bound.}
For this direction, we need only the assumption \(p\ge2d+4\).
Let $r:=f_s(n, p, sQ-d)$, and let \(\phi\) be an \(s\)-set coloring of \(E(K_n)\)
using exactly \(r\) colors, such that $|\cup_{e\in E(P)}\phi(e)| \ge sQ -d$. We will construct a family
\(\mathcal F\) of \(s\binom{n}{2}-r\) distinct \(4\)-subsets of
\(V(K_n)\) such that the union of any \(d+1\) members of
\(\mathcal F\) has size at least \(p+1\). By the definition of
\(F^{(4)}(n,p,d+1)\), this gives
\(
s\binom{n}{2}-r=|\mathcal F|\le F^{(4)}(n,p,d+1),
\)
which yields the desired lower bound for $r$.

For each color \(\alpha\), fix an edge \(e_\alpha\)
carrying \(\alpha\). For every other edge \(e\) carrying
\(\alpha\), let $A_{\alpha, e}$ be a four-set containing the endpoints
of \(e_\alpha\) and \(e\), adding an arbitrary fourth
vertex if the edges are adjacent.   This gives an indexed family $\mathcal F$
of \(s\binom{n}{2}-r\) four-sets, one for each repetition.

If a \(p\)-set \(P\) contains \(a\ge1\) members $A_{\alpha, e}\in \mathcal F$
for \(\alpha\), then \(E(P)\) contains \(e_\alpha\)
and at least \(a\) other distinct edges carrying
\(\alpha\). Thus \(\alpha\) contributes at least \(a\)
to the color repetition counting in  \(\rho(E(P)):= sQ - |\cup_{e\in E(P)}\phi(e)|\). Summing over all colors, we see that
\(P\) contains at most \(\rho(E(P))\le d\) indexed
members. Hence any \(d+1\) indexed members have union
of size at least \(p+1\).

It remains to make the four-sets distinct. For \(d=1\) they
are already distinct, since two copies of the same four-set
have union of size \(4\le p\). For \(d\ge2\),
Claim~\ref{claim:safe-replacement} below allows us to replace
one copy of a repeated four-set by a new four-set without
violating the union condition. Each replacement increases the
number of distinct four-sets by one while preserving the size
of the family. Iterating until all \(s\binom{n}{2}-r\) four-sets are
distinct gives \(s\binom{n}{2}-r\le F^{(4)}(n;p,d+1)\), and hence
\[
 f_s(n,p,sQ-d)\ge s\tbinom{n}{2}-F^{(4)}(n;p,d+1).
\]

\begin{claim}\label{claim:safe-replacement}
Let \(A\) be a repeated four-set in an indexed family satisfying
the union condition. There is a four-set \(A'\) outside the family
with \(|A\cap A'|=3\) such that replacing one copy of \(A\)
by \(A'\) preserves the union condition.
\end{claim}
\begin{proof}
Of the \(4(n-4)\) four-sets meeting \(A\) in three vertices,
at most \(d-2\) already occur. Indeed, \(d-1\) of them together
with two copies of \(A\) would have union of size at most
\(4+(d-1)\le p\). Since \(n\ge2d+4\), we can choose such a
four-set \(A'\) outside the family.

Suppose that replacing one copy of \(A\) by \(A'\) violates
the union condition. A violating selection must consist of
\(A'\) and \(d\) old members \(B_1,\ldots,B_d\). None of the
\(B_i\) can equal \(A\), since otherwise restoring the removed
copy of \(A\) would not enlarge the union. Moreover, the old
union \(U=A\cup B_1\cup\cdots\cup B_d\) has size at least
\(p+1\) and loses at most one vertex in the replacement.
Thus \(|U|=p+1\).

Replacing any \(B_i\) by a second copy of \(A\) now gives
\(d+1\) old members whose union is contained in \(U\) and
must therefore equal \(U\). Hence every vertex of \(U\setminus A\)
belongs to at least two of the \(B_i\), giving 
\( 4d=\sum_{i=1}^d|B_i|\ge2|U\setminus A|=2(p-3)\), 
contrary to \(p\ge2d+4\).
\end{proof}

\paragraph{The upper bound.}
Put \(r^*=F^{(4)}(n;p,d+1)\). Our goal is to construct an
admissible coloring with exactly \(r^*\) repetitions.
Since any \(d\) distinct four-sets satisfy the union condition
vacuously, \(r^*\ge d\). If \(r^*=d\), start with \(s\) private
colors on each edge and pick \(d+1\) distinct edges. On each selected
edge, replace one private color by the same new color \(\alpha\).
This creates exactly \(d\) repetitions in all, so the
resulting coloring is admissible and uses \(s\binom{n}{2}-d\)
colors.

Suppose \(r^*\ge d+1\). To save one color for each four-set,
it suffices to find an extremal family \(\mathcal A\) and
choose a perfect matching on each member so that the matchings
are pairwise edge-disjoint. Indeed, assign a distinct color \(\alpha_A\) to each
\(A\in\mathcal A\) and use it on both edges of the
matching on \(A\). Fill the remaining positions in
each edge label with private colors. Since \(\alpha_A\)
contributes one repetition on \(P\) precisely when
\(A\subseteq P\), we have
\[
 \rho(E(K_n))=r^*
 \quad\text{and}\quad
 \rho(E(P))=|\{A\in\mathcal A:A\subseteq P\}|\le d
 \qquad\left(P\in\tbinom{[n]}p\right).
\]

Let $\mathcal A$ be an extremal family, and let $H$ be the
graph with vertex set $\mathcal A$ in which two distinct
members are adjacent if and only if they share at least two
vertices. Since members belonging to different components
of $H$ share at most one vertex, we may choose the perfect
matchings independently in each component.

For a component of $H$ with at most three members, a greedy choice
suffices. Indeed, the edges of $K_4$ can be partitioned into
three perfect matchings. Since two distinct four-sets share
at most three vertices, each previously chosen perfect matching
excludes at most one of the three perfect matchings on the
current four-set. As there are at most two previously chosen
matchings in the component, at least one choice remains.

To see which larger components can occur, order the members
\(A_1,\ldots,A_h\) of a component so that each after the first
is adjacent to an earlier member and hence adds at most two
vertices. For a lower bound on the size of the union of the
first \(t\) members, extend them to \(d+1\) members of
\(\mathcal A\). Each additional member contributes at most
four vertices. Thus for
\(1\le t\le\min\{h,d+1\}\),
\( p+1-4(d+1-t)
 \le \left|\bigcup_{i=1}^t A_i\right|
 \le 2t+2\). 
It follows that
\[
 t\le h^*:=\left\lfloor\frac{4d+5-p}{2}\right\rfloor
       =2d+2-\lfloor p/2\rfloor.
\]
Since \(p\ge2d+4\) gives \(h^*\le d\), taking
\(t=\min\{h,d+1\}\) yields \(h\le h^*\). The additional
hypothesis \(p\ge4d-6\) gives \(h^*\le5\).
This leaves just two cases.

\paragraph{The case \(4\le h=h^*\).}
Taking \(t=h=2d+2-\lfloor p/2\rfloor\) in the same bounds and using \(h=h^*\) gives
\[
 2h+1\le p+1-4(d+1-h)
 \le \left|\bigcup_{i=1}^h A_i\right|\le 2h+2.
\]
Thus each member after the first adds two new vertices,
with at most one exception adding just one.

Choose any perfect matching on \(A_1\). Whenever a member adds
two vertices, match them to the two old vertices. Both edges
are new. Moreover, until the exceptional step the chosen edges
form a forest, since each new edge adds a leaf. If a member
adds just one vertex \(w\), let \(x,y,z\) be its old vertices.
A forest contains no triangle, so at least one of \(xy,xz,yz\),
say \(xy\), is unused. Choose \(\{xy,zw\}\). Every subsequent
member adds two vertices, so we can proceed as before.

\paragraph{The case \(h=4\) and \(h^*=5\).}
We construct the four required matchings directly,
replacing the four members of the component if necessary. 
If two members \(A,B\) meet in at most two vertices, choose
a matching on \(A\) containing no edge of \(K_n[B]\).
Choose matchings greedily on the other two members, leaving
\(B\) until last. Since the matching on \(A\) excludes no
matching on \(B\), at least one choice remains for \(B\).

It remains to consider four members meeting pairwise in at
least three vertices. Their union \(W\) has size at most seven.
Since \(h^*=5\), we have \(d\ge5\) and \(p\in\{4d-6,4d-5\}\).
For any \(d-3\) members \(B_1,\ldots,B_{d-3}\) outside the
component, we have
\[
 p+1\le\left|W\cup\bigcup_{i=1}^{d-3}B_i\right|
 \le |W|+4(d-3)\le 4d-5.
\]
Thus \(p=4d-6\), \(|W|=7\), and equality holds throughout
for every choice of the \(d-3\) members. Since \(d-3\ge2\),
all outside members are disjoint from \(W\) and pairwise disjoint.

Since \(|A_1\cup A_2|=5\) and \(|W|=7\), each of \(A_3,A_4\)
contains a vertex outside \(A_1\cup A_2\). To meet both
\(A_1\) and \(A_2\) in three vertices, each must therefore
contain the triple \(A_1\cap A_2\). Four edge-disjoint perfect
matchings are impossible, as each would use one of the three
edges on this triple.

We therefore replace the four members of this component
by four other four-sets on \(W\) that admit pairwise
edge-disjoint perfect matchings. Label the vertices of \(W\)
by \(1,\ldots,7\) so that \(A_1\cap A_2=\{5,6,7\}\), and take
as the new four-sets the supports of the matchings 
\( \{12,34\}\),  \( \{13,56\}\), \( \{14,27\}\), \(\{23,57\}\), 
where \(ij\) denotes the edge \(\{i,j\}\).
The eight edges are distinct and the four supports have union
\(W\). Any \(d+1\) members including all four new members have
union of size \(7+4(d-3)=p+1\). If they include one, two or
three new members, their union has size at least
\(4+4(d-2)>p\). Otherwise they are pairwise disjoint.
Thus the new family is still extremal, and we may choose
arbitrary perfect matchings on the members outside \(W\).

In all cases we obtain an admissible coloring with \(s\binom{n}{2}-r^*\)
colors. This proves~\eqref{quad:eq:saving}.

\subsection{Proof of part~\textup{(ii)}}

Fix an even \(p\ge6\) and put \(k=p/2-1\) and \(d=k-1\).
Since \(p=2d+4\), the lower bound just proved applies even
when \(p<4d-6\). For the upper bound, append \(s-1\) private
colors to each edge of an optimal ordinary \((p,Q-d)\)-coloring.
This gives
\begin{equation}\label{quad:eq:sandwich}
 s\binom{n}{2}-F^{(4)}(n;p,k)
 \le f_s(n,p,sQ-d)
 \le (s-1)\binom{n}{2}+f(n,p,Q-d).
\end{equation}
For the leading term, it suffices to show that these bounds
differ by \(o_p(n^2)\) uniformly in \(s\). Their difference is
\[
 f(n,p,Q-k+1)-\tbinom{n}{2}+F^{(4)}(n;p,k),
\]
which is independent of \(s\) and is \(o_p(n^2)\) by the limit
relation of Bennett, Cushman, and Dudek~\cite[Theorem~5]{BCDthresholds}.
By Chao, Huang, and Liu~\cite[Theorem~1.1]{CHL},
\[
 F^{(4)}(n;2k+2,k)=
 \begin{cases}
 (1/11+o_k(1))n^2,&k\text{ odd},\\
 (1/12+o_k(1))n^2,&k\text{ even}.
 \end{cases}
\]
Since \(p=2k+2\), odd \(k\) corresponds to \(p\equiv0\pmod4\)
and even \(k\) to \(p\equiv2\pmod4\).
Hence, uniformly in \(s\),
\[
 f_s(n,p,sQ-d)=s\tbinom{n}{2}-c_p n^2+o_p(n^2).
\]
For fixed \(s\), the coefficient of \(n^2\) is \(s/2-c_p\).

\paragraph{The six-vertex case.}
For \(p=6\) and \(d=1\), identity~\eqref{quad:eq:saving} gives
\[
 f_s(n,6,15s-1)=s\tbinom{n}{2}-F^{(4)}(n;6,2).
\]
Two four-sets have union of size at least seven exactly
when they intersect in at most one vertex. Hence
\(F^{(4)}(n;6,2)\) equals the maximum number
\(\mathsf P_4(n)\) of edge-disjoint copies of \(K_4\)
in \(K_n\). Each vertex lies in at most \(\lfloor(n-1)/3\rfloor\)
copies, so counting vertex incidences gives
\( \mathsf P_4(n)\le
 U(n):=\left\lfloor\frac n4
 \left\lfloor\frac{n-1}{3}\right\rfloor\right\rfloor\). 
The exact packing formula of Brouwer~\cite{Brouwer} is
summarized by Reid and Rosa~\cite[p.~18]{ReidRosa}.
For \(n=17\) and \(n=19\), see Brouwer~\cite{Brouwer17}
and Stinson~\cite{Stinson19}, respectively.
It gives \(\mathsf P_4(n)=U(n)-\epsilon(n)\), where
\[
 \epsilon(n)=
 \begin{cases}
  3,& n=19,\\
  2,& n\in\{8,10,11\},\\
  1,& n\in\{9,17\}\text{ or }
      (n\equiv7,10\pmod{12}\text{ and }n\notin\{10,19\}),\\
  0,& \text{otherwise}.
 \end{cases}
\]
Thus for all \(n\ge6\) and \(s\ge1\),
\begin{equation}\label{quad:eq:six}
 f_s(n,6,15s-1)
 =s\binom n2-
 \left\lfloor\frac n4\left\lfloor\frac{n-1}{3}\right\rfloor\right\rfloor
 +\epsilon(n).
\end{equation}
Since \(U(n)=\frac 1 6 \binom{n}{2}+O(n)\) and \(\epsilon(n)\le3\), we obtain
\(
 f_s(n,6,15s-1)=\left(s-\frac16\right)\binom n2+O(n)
\)
uniformly in \(s\). If \(n\equiv1,4\pmod{12}\), then
\(U(n)=\frac 1 6 \binom{n}{2}\) and \(\epsilon(n)=0\), so the error term vanishes.

%======================================
%Proof of Theorem 3
%======================================

\section{Proof of Theorem~\ref{thm:coef-lin}}\label{sec:linear-proof}

At the linear threshold \(q_{\rm lin}=sQ-p+3\), the admissibility
criterion from Section~\ref{sharp:sec:log-improvement} becomes
\[
 \rho(E(P))\le p-3
 \qquad\text{for every }P\in\tbinom{[n]}p.
\]
For each color \(\alpha\in[r]\), let \(F_\alpha\) be the
spanning subgraph of \(K_n\) formed by the edges whose labels
contain \(\alpha\). Thus \( \sum_{\alpha\in[r]} e(F_\alpha)=s\binom{n}{2} \).

\subsection{Cliques of order at least five}

Since \(q_{\rm lin}=sQ-(p-2)+1\), the upper bound
follows from Corollary~\ref{sharp:cor:coefficients}%
\textup{(i)} with \(t=1\).
It remains to prove the lower bound.

Consider an admissible coloring with palette \([r]\).
At each vertex the incident edges carry \(s(n-1)\) color
occurrences, of which at least \(s(n-1)-r\) are repetitions.
Each such repetition involves two incident edges and hence
three vertices. 
If the repetitions can be recorded as distinct
triples, with at most \(p-3\) triples in each \(p\)-set, then
their total number is at most \(F^{(3)}(n;p,p-2)\).

Our argument consists of two counting steps. First, for each
color $\alpha$, we show that we can delete at most
\( g_p=(p-4)\left\lfloor\frac{p-1}{3}\right\rfloor \)
edges from $F_\alpha$ to obtain a spanning forest $T_\alpha$.
By pairing incident edges in these forests, we construct a
$3$-uniform multihypergraph $\mathcal L$ satisfying
\[
 |E(\mathcal L)|\ge sn(n-1)-r(n+2g_p).
\]
Second, we show that deleting at most $b_pn$ duplicate
edge occurrences from $\mathcal L$, where $b_p=(p-3)/3$,
yields a simple $3$-uniform hypergraph in which no $p-2$
edges span at most $p$ vertices. Consequently,
\( |E(\mathcal L)|\le F^{(3)}(n;p,p-2)+b_pn \).
Combining these two estimates gives
\begin{equation}\label{lin:eq:general-finite}
 f_s(n,p,q_{\rm lin})(n+2g_p)
 \ge sn(n-1)-F^{(3)}(n;p,p-2)-b_pn.
\end{equation}

To see how~\eqref{lin:eq:general-finite} gives the desired
coefficient, apply Theorems~2.3 and~2.4 of Chao, Huang, and
Liu~\cite{CHL} to three-uniform hypergraphs with \(t=2\) and
\(k=p-2\) in their notation. Together these results cover both
parities of \(k\) and give
\[
 F^{(3)}(n;p,p-2)
 \le \frac{2}{2\binom32-1}\binom n2+(p-3)^2n
 =\frac15 n(n-1)+(p-3)^2n.
\]
Substituting into~\eqref{lin:eq:general-finite} and dividing
by \(n+2g_p\), we obtain
\(  f_s(n,p,q_{\rm lin})\ge
 \left(s-\frac15\right)n-O_{p,s}(1)\).

\paragraph{Proof of~\eqref{lin:eq:general-finite}.}
Counting at each vertex separately can overcount repetitions.
A color on all three edges of a triangle contributes one
repetition at each vertex but only two in total. We therefore
first remove the cycles from each \(F_\alpha\).

Every \(p\)-set spans at most \(p-2\) edges of \(F_\alpha\), since
\(p-1\) such edges would give \(p-2\) repetitions of \(\alpha\).
By the proof of Claim~\ref{claim:sparse}, the components of
\(F_\alpha\) containing a cycle together have at most \(p-1\)
vertices. There are at most \(\lfloor(p-1)/3\rfloor\) such
components. Each has at most \(p-2\) edges, of which at least
two belong to a spanning tree. Thus we can reduce \(F_\alpha\) to
a spanning forest \(T_\alpha\) by deleting at most \(g_p\) edges.
Each deletion costs at most one repetition at each endpoint,
so the total loss over all colors is at most \(2g_p r\).

To control the count on every vertex set, we form a graph
on \(E(T)\) for each nontrivial component \(T\) of \(T_\alpha\).
At each vertex \(v\) of \(T\), choose one incident edge
and link it to each of the other incident edges. The resulting
graph is connected, since \(T\) is connected and the edges
at each vertex are linked in a star. It has
\(\sum_{v\in V(T)}(d_T(v)-1)=|E(T)|-1\) links and is therefore
a tree.

Record each link as the triple spanned by its two edges.
Over all colors this gives a \(3\)-uniform multihypergraph
\(\mathcal L\). Writing \(x_+=\max\{x,0\}\), we have
\begin{equation}\label{lin:eq:forest-count}
 |E(\mathcal L)|
 =\sum_{\alpha\in[r]}\sum_{v\in[n]}(d_{T_\alpha}(v)-1)_+
 \ge 2\sum_{\alpha\in[r]} e(T_\alpha)-rn
 \ge 2s\tbinom{n}{2}-r(n+2g_p).
\end{equation}
The last inequality follows from
\(\sum_{\alpha\in[r]} e(T_\alpha)\ge s\tbinom{n}{2}-rg_p\).

For any \(U\subseteq[n]\), the links of color \(\alpha\) recorded
inside \(U\) form a forest on \(E(T_\alpha[U])\). Hence
\[
 |E(\mathcal L[U])|
 \le \sum_{\alpha\in[r]}(e(T_\alpha[U])-1)_+
 \le \sum_{\alpha\in[r]}(e(F_\alpha[U])-1)_+
 =\rho(E(U)).
\]
Thus each \(p\)-set contains at most \(p-3\) triples, counted
with multiplicity. Equivalently, any \(k=p-2\) occurrences
span at least \(p+1\) vertices.

It remains to bound the number of occurrences discarded
when we keep just one copy of each repeated triple.
Fix a vertex \(v\) and list all occurrences of repeated
triples containing \(v\), grouping copies of the same
triple consecutively. If the list had length at least \(k\),
its first \(k\) entries would involve at most \(\lceil k/2\rceil\)
distinct triples, since every group except possibly the last
contributes at least two entries. These \(k\) occurrences
would span at most \(1+2\lceil k/2\rceil\le p\) vertices,
a contradiction. Thus at most \(k-1\) such occurrences contain
each vertex. Counting incidences, the total number of
occurrences of repeated triples is at most
\(n(k-1)/3=b_p n\), which also bounds the number discarded.

The remaining triples are distinct and still satisfy the union
condition, so there are at most \(F^{(3)}(n;p,k)\) of them.
Together with~\eqref{lin:eq:forest-count}, this gives
\[
 sn(n-1)-r(n+2g_p)
 \le |E(\mathcal L)|\le F^{(3)}(n;p,p-2)+b_p n.
\]
Taking \(r=f_s(n,p,q_{\rm lin})\) proves~\eqref{lin:eq:general-finite}.

\medskip

Dividing the bounds for \(f_s(n,p,q_{\rm lin})\) by \(sn\)
and letting \(n\to\infty\) with \(p,s\) fixed, we obtain
\[
 1-\frac{1}{5s}
 \le\liminf_{n\to\infty}\frac{f_s(n,p,q_{\rm lin})}{sn}
 \le\limsup_{n\to\infty}\frac{f_s(n,p,q_{\rm lin})}{sn}
 \le1.
\]
Letting \(s\to\infty\) proves both iterated-limit assertions.

\subsection{The four-vertex case}

In the construction used to prove
Corollary~\ref{sharp:cor:coefficients}\textup{(i)}
with \(t=1\), we have \(h_3=1\).
Thus the labels of all edges incident with a given
vertex are pairwise disjoint, requiring at least
\(s(n-1)\) colors. To reduce the leading coefficient
from \(s\) to \(s-1/6\), we must allow repetitions
on incident edges.

\paragraph{The lower bound}
When \(p=4\), each four-set allows just one repetition.
In an admissible coloring with palette \([r]\), every
nontrivial component of \(F_\alpha\) is a \(K_2\) or a
\(P_3\), the path on three vertices. Indeed, any connected
graph with at least three edges contains three edges on at
most four vertices, which would give two repetitions of \(\alpha\).
Let \(t_\alpha\) be the number of \(P_3\)-components of
\(F_\alpha\). Each such component contributes four to the
degree sum and uses only three vertices, so
\(2e(F_\alpha)\le n+t_\alpha\).

The triples supporting these paths, taken over all colors,
meet pairwise in at most one vertex. Components of the same
color are disjoint, and two triples of different colors
sharing at least two vertices would give two repetitions on
at most four vertices. Counting pairs of vertices gives
\(\sum_{\alpha\in[r]} t_\alpha\le \tbinom{n}{2}/3\), and hence
\[
 2s\tbinom{n}{2}=2\sum_{\alpha\in[r]} e(F_\alpha)
 \le rn+\sum_{\alpha\in[r]} t_\alpha\le rn+\tbinom{n}{2}/3.
\]
Thus \(r\ge(s-1/6)(n-1)\). A single four-set requires
\(6s-1\) colors, so
\[
 r\ge\max\left\{6s-1,
 \left\lceil\left(s-\frac16\right)(n-1)\right\rceil\right\}.
\]

\subsubsection*{The upper bound}

Equality in \(\sum_{\alpha\in[r]}t_\alpha\le \frac {1}{3} \binom{n}{2}\) forces the
triples supporting the paths to form a Steiner triple system,
since they must cover each vertex pair exactly once.
We adapt the construction of Joos and Mubayi~\cite[Section~4]{JM}
by fixing such a system in advance and placing one repetition
on each triple.

\paragraph{The triangle construction.}
Fix \(s\ge1\) and \(\varepsilon>0\).
For all sufficiently large \(n\equiv3\pmod6\), we construct
an admissible coloring with palette \([r]\), where
\[
 r=\left\lceil\left(s-\frac16+\varepsilon\right)n
   \right\rceil.
\]
All implicit constants below may depend on \(s\) and
\(\varepsilon\).

By Kirkman's theorem~\cite{Kirkman}, there is a Steiner triple
system \(\mathcal T\) on \([n]\). A \emph{gadget} on
\(T\in\mathcal T\) is a labeling \(S=(S_e)_{e\in E(T)}\)
with \(S_e\in\binom{[r]}s\) and
\[
 \left|\bigcup_{e\in E(T)} S_e\right|=3s-1.
\]
Thus exactly one color occurs twice and every other color
used on \(T\) occurs once.
We call the common endpoint of the two edges carrying the
repeated color the \emph{center} of the gadget. Our aim is to
choose one gadget on each triple so that every four-set has
at most one repetition.

As in the proof of Theorem~\ref{sharp:thm:log-dichotomy}, we
encode these choices by a matching in an auxiliary hypergraph
\(G\). Here each auxiliary edge specifies the labels on an
entire Steiner triple. Since a triple \(T\) already has one
repetition, no edge from a vertex \(x\in T\) to a vertex
outside \(T\) may use a color of \(T\), even one used only on
the edge opposite \(x\). To enforce this last restriction, we
limit the colors available at each vertex.

Fix a constant \(\theta\in(0,1)\) to be chosen below.
Independently for each \((v,\alpha)\in[n]\times[r]\), declare
\(\alpha\) available at \(v\) with probability \(\theta\).
Retain a gadget on \(T\) if its repeated color is available
at all three vertices and each other color it uses is available
at both endpoints of its edge but unavailable at the third
vertex.

To prevent two selected gadgets from using the same
vertex--color pair or placing the same two colors together
in a label, we record both types of pairs in \(G\).
Let \(G\) have vertex partition \(A\cup B\), where
\(A=\{a_T:T\in\mathcal T\}\) and \(B\) is the disjoint union of
\[
 \mathcal V=\{(v,\alpha)\in[n]\times[r]:
              \alpha\text{ is available at }v\},
 \quad
 \mathcal U=\{b_{\alpha\alpha'}:
              \{\alpha,\alpha'\}\in\tbinom{[r]}2\}.
\]
Here \(b_{\alpha\alpha'}=b_{\alpha'\alpha}\). For each retained
gadget \(S\) on \(T\), include in \(G\) the edge
\[
 g(T,S)=\{a_T\}
 \cup\bigcup_{e\in E(T)}(e\times S_e)
 \cup\bigcup_{e\in E(T)}
 \bigl\{b_{\alpha\alpha'}:\{\alpha,\alpha'\}\in\tbinom{S_e}2\bigr\}.
\]
The vertex--color pairs in \(g(T,S)\) determine \(S\). 
Only the repeated color is represented at all three vertices of \(T\). 
Each other color is represented at the endpoints of its edge, 
and the unique edge bearing \(s\) such colors lies opposite the center. 
Thus \(g(T,S)\) contains \(3+2(3s-2)=6s-1\) vertices of \(\mathcal V\). 
No color pair occurs together on two edges of \(T\), so \(g(T,S)\) contains
\(3\binom s2\) vertices of \(\mathcal U\) and has size \(6s+3\binom s2\).

A matching \(M\) in \(G\) induces a partial \(s\)-set coloring
\(\psi_M\) of \(K_n\) by setting \( \psi_M(e)=S_e\) for \( g(T,S)\in M\) and \(e\in E(T)\). 
This is well defined since at most one edge of \(M\) contains \(a_T\) 
and every edge of \(K_n\) lies in a unique Steiner triple. 
Now suppose that \(M\) covers \(A\), so that \(\psi_M\) is an \(s\)-set coloring of \(K_n\).

The key property of \(\psi_M\) is that for every \(T\in\mathcal T\), \(x\in T\) and \(z\notin T\),
\(  \psi_M(xz)\cap\bigcup_{e\in E(T)}\psi_M(e)=\varnothing\).  
Indeed, any color \(\alpha\in\psi_M(xz)\) is available at \(x\).
If it also occurred on \(T\), the rule for retaining gadgets
would force it to occur on an edge of \(T\) incident with \(x\).
The two edges of \(M\) corresponding to \(T\) and the triple
containing \(xz\) would then share \((x,\alpha)\).

In particular, incident edges in different Steiner triples have disjoint labels. 
If a four-set \(X\) contains a Steiner triple \(T\), 
the three edges joining the fourth vertex to \(T\) lie in distinct triples. 
Their labels are therefore pairwise disjoint and avoid all colors on \(T\). 
Hence \(X\) has exactly one repetition.

It remains to consider a four-set \(X\) containing no Steiner triple. 
Its six edges lie in distinct triples, so only opposite edges can share a color. 
They can share at most one, since two common colors \(\alpha,\alpha'\) would force the corresponding
edges of \(M\) to share \(b_{\alpha\alpha'}\). 
Thus \(X\) has at least two repetitions precisely when two different pairs
of opposite edges repeat distinct colors. Equivalently,
\(X\) contains an \emph{alternating four-cycle} \(xyzwx\) satisfying
\[
 \alpha\in\psi_M(xy)\cap\psi_M(zw),\quad
 \alpha'\in\psi_M(yz)\cap\psi_M(wx),\quad \alpha\ne\alpha'.
\]
Since the four cycle edges belong to distinct Steiner triples,
the violation is already present in a submatching of \(M\) of size four.

We therefore define the obstruction hypergraph \(\mathcal H\)
on \(E(G)\) by taking as its edges the matchings \(M'\) of
size four whose gadgets supply, one each, the edges of an
alternating four-cycle in \(\psi_{M'}\). Thus an \(A\)-perfect
matching in \(G\) induces an admissible coloring if and only
if it is \(\mathcal H\)-avoiding.

To find such a matching, we verify the hypotheses of
Theorem~\ref{lemma:DP-criterion} with
\[
 u=6s+3\binom s2,\quad g=4,\quad \beta=\frac1{6s-2}.
\]
Let \(\eta\) and \(D_0\) be the constants given by that theorem.

\paragraph{(1) Degrees in \(G\).}
We choose \(\theta\) so that the expected degrees on \(B\)
are smaller by a fixed proportion than those on \(A\).
For each triple \(T\), there are three choices for the center
and \(r\) choices for the repeated color. We distribute
\(3s-2\) further distinct colors among the three edges,
\(s-1\) on each edge incident with the center and \(s\) on
the opposite edge. This gives \(3(r)_{3s-1}/((s-1)!^2s!)\)
gadgets on \(T\). Each requires \(6s-1\) available and
\(3s-2\) unavailable vertex--color pairs. Thus
\[
 D_*:=\mathbb E d_G(a_T)=
 \frac{3(r)_{3s-1}}{(s-1)!^2s!}
 \theta^{6s-1}(1-\theta)^{3s-2}
 =\Theta(n^{3s-1}).
\]
Each vertex \(v\) lies in \((n-1)/2\) triples. By symmetry,
the expected contribution of each such triple to the degree
of a fixed pair \((v,\alpha)\) is \((6s-1)D_*/(3r)\), counting
an unavailable pair as having degree zero. We therefore divide
by \(\theta\) to condition on availability. Counting also the
\(3\binom s2\) color pairs per gadget over the \(\frac13\binom n2\) triples
gives
\[
 \begin{aligned}
 \frac{\mathbb E[d_G((v,\alpha))\mid(v,\alpha)\in\mathcal V]}{D_*}
 &=\frac{(6s-1)(n-1)}{6r\theta},\\
 \frac{\mathbb E d_G(b_{\alpha\alpha'})}{D_*}
 &=\frac{\binom{n}{2}\binom s2}{\binom r2}.
 \end{aligned}
\]
To interpret the first ratio, note that a matching covering
\(A\) uses an average of \( \frac{(6s-1)|\mathcal T|}{n}
 =\left(s-\frac16\right)(n-1)\) 
vertex--color pairs per vertex, while \(r\theta\) is the
expected number available there.

Since \(r/n\to s-\frac16+\varepsilon\), we may choose
a constant \(\theta\in(0,1)\) sufficiently close to one
such that 
\( \theta\left(s-\frac16+\varepsilon\right)>s-\frac16\). 
The two ratios then tend to
\[
 \frac{s-1/6}{\theta(s-1/6+\varepsilon)}<1
 \qquad\text{and}\qquad
 \frac{s(s-1)}{2(s-1/6+\varepsilon)^2}<1,
\]
respectively. Choose \(0<\delta<1/8\) so that both ratios
are at most \(1-4\delta\) for all sufficiently large \(n\).

To preserve this gap simultaneously at all vertices, we apply
McDiarmid's inequality~\cite{McD} to the independent availability
indicators. On a fixed triple, prescribing \(j\le3s-1\) distinct
colors leaves \(3s-1-j\) colors to choose. Since \(r=\Theta(n)\),
this gives \(O(r^{3s-1-j})=O(D_*/n^j)\) possible gadgets.
There are none if \(j>3s-1\).

For \(d_G(a_T)\), only the \(3r=O(n)\) indicators on \(T\)
matter. Changing one affects \(O(D_*/n)\) gadgets.

For \(d_G((v,\alpha))\), condition on \((v,\alpha)\in\mathcal V\).
Changing the status of another color at \(v\) prescribes two
colors on \(O(n)\) possible triples. Changing the status of
\(\alpha\) at another vertex prescribes one color on a unique
triple. Each of these \(O(n)\) changes affects \(O(D_*/n)\)
gadgets. Each remaining indicator prescribes two colors on a
unique triple and affects \(O(D_*/n^2)\) gadgets.

For \(d_G(b_{\alpha\alpha'})\) with \(s\ge2\), changing the
status of a color at a vertex affects only the \(O(n)\)
triples through that vertex. Both \(\alpha\) and \(\alpha'\)
are already prescribed. Thus each of the \(O(n)\) indicators
for these two colors affects \(O(D_*/n)\) gadgets, while
any other indicator prescribes a third color and affects
\(O(D_*/n^2)\) gadgets. For \(s=1\) all color-pair degrees
are zero.

In each case the sum of the squared bounded-difference
constants is \(O(D_*^2/n)\). Thus the probability of a
deviation of at least \(\delta D_*\) is at most
\(2\exp(-\Omega(n))\).
For a vertex--color pair this also bounds the probability
that it is available and its degree deviates from its
conditional mean by at least \(\delta D_*\). A union bound
over the \(O(n^2)\) possible vertices gives a realization with
\[
 \min_{a\in A}d_G(a)\ge(1-\delta)D_*,
 \qquad
 \max_{z\in B}d_G(z)\le(1-3\delta)D_*.
\]
Fix such a realization and put \(D=\lfloor(1-2\delta)D_*\rfloor\).
Since \(D=\Theta(D_*)=\Theta(n^{3s-1})\), for all sufficiently
large \(n\) we have \(D\ge D_0\) and
\[
 \max_{z\in B}d_G(z)\le D,\qquad
 \frac{\min_{a\in A}d_G(a)}{D}
 \ge\frac{1-\delta}{1-2\delta}\ge1+D^{-\eta}.
\]

\paragraph{(2) Pair codegrees in \(G\).}
Fix two distinct vertices of \(G\) with positive codegree.
A vertex \(a_T\) fixes the triple, as do two vertex--color
pairs with different original vertices. In either case at
least one color is fixed. Two pairs at the same vertex, or
a vertex--color pair together with a color pair, fix an
original vertex and at least two colors. Two distinct color
pairs fix at least three colors, a case that cannot arise
when \(s=1\).

In these three cases there are \(1\), \(O(n)\) and \(O(n^2)\)
possible triples, respectively. On each triple, prescribing
\(j\) distinct colors leaves \(O(D/n^j)\) choices of a gadget
by the preceding count. Thus every pair codegree is
\(O(D/n)=o(D^{1-\beta})\), since \(D^\beta=\Theta(n^{1/2})\).

\paragraph{(3) Degrees in \(\mathcal H\).}
Fix a gadget and choose its cycle edge and the color it
contributes to the alternating four-cycle in \(O_s(1)\) ways.
There are \(O(n^2)\) choices for the other two cycle vertices
and \(O(r)\) choices for the second color. Each remaining
cycle edge determines a Steiner triple and prescribes one
color on it, leaving \(O(D/n)\) choices for its gadget.
Thus \(\Delta_4(\mathcal H)=O\bigl(n^2r(D/n)^3\bigr)=O(D^3)\),
so \(\Delta_4(\mathcal H)\le\eta D^3\log D\) for large \(n\).
There are no edges of size three in \(\mathcal H\).

\paragraph{(4) Codegrees in \(\mathcal H\).}
For two fixed gadgets, choose their cycle edges and the
colors on them in \(O_s(1)\) ways. If the edges are adjacent,
they fix three vertices and both colors of the cycle. If
they are opposite, they fix all four vertices and one color.
In either case there are \(O(n)\) choices for the remaining
vertex or color and \(O(D/n)\) choices for each of the two
remaining gadgets, giving \(O(n(D/n)^2)=O(D^2/n)\) completions.

For three fixed gadgets, choosing their cycle edges and colors
determines all four vertices and both colors. The remaining
edge prescribes a triple and one color, leaving \(O(D/n)\)
choices. Hence
\[
 \Delta_{4,2}(\mathcal H)=O(D^2/n)=o(D^{2-\beta}),\qquad
 \Delta_{4,3}(\mathcal H)=O(D/n)=o(D^{1-\beta}).
\]

\medskip

Theorem~\ref{lemma:DP-criterion} now gives an 
\(\mathcal H\)-avoiding \(A\)-perfect matching in \(G\), and
hence an admissible coloring with at most \(r\) colors.
For general \(n\), let \(n'\ge n\) be the least integer with
\(n'\equiv3\pmod6\). Restricting the coloring of \(K_{n'}\)
to \(n\) vertices uses at most \(\lceil(s-\frac16+\varepsilon)n'\rceil\)
colors. Since \(n'\le n+5\), we obtain
\[
 \limsup_{n\to\infty}\frac{f_s(n,4,6s-1)}n
 \le s-\frac16+\varepsilon.
\]
Letting \(\varepsilon\downarrow0\) and applying the lower bound
gives \(f_s(n,4,6s-1)=(s-1/6)n+o_s(n)\), as required.

%======================================
%Proof of Theorem 4
%======================================

\section{Fractional set-colorings}\label{sec:LP}

We first prove Theorem~\ref{thm:f_s/s} and then examine the
difference between the integer and fractional optima on seven vertices.  
Here \(q\) denotes an integer in \([Q]\), whereas \(\lambda\) may be any real number in \([1,Q]\). 
The corresponding union requirements are \(sq\) and \(\lceil s\lambda\rceil\), respectively. 
 We use the notation of \eqref{frac:eq:relaxation}.

\subsection{Proof of part~\textup{(i)} of Theorem~\ref{thm:f_s/s}}

Following the standard formulation of fractional
coloring~\cite[Section~3.1]{SU}, we group colors
according to their supports.
Given an admissible \(s\)-set coloring with requirement
\(\lceil s\lambda\rceil\), let \(z_F\) denote the number
of colors with support \(F\in\mathcal F\).
Then
\[
 \sum_{F\ni e}z_F=s\quad(e\in E(K_n)),\qquad
 \sum_{F:\,F\cap E(P)\ne\varnothing}z_F
 \ge\lceil s\lambda\rceil
 \quad\left(P\in\binom{[n]}p\right).
\]
Conversely, any nonnegative integral solution to these
constraints yields such a coloring by introducing \(z_F\)
distinct colors for each \(F\in\mathcal F\) and assigning
them to precisely the edges of \(F\).

Since the total number of colors is \(\sum_F z_F\)
and \(z/s\) is feasible in~\eqref{frac:eq:relaxation},
we obtain
\begin{equation}\label{frac:eq:lower}
 f_s(n,p,\lceil s\lambda\rceil)\ge s\Phi(n,p,\lambda)
 \qquad(1\le\lambda\le Q).
\end{equation}

We now show that for integral \(\lambda=q\), this lower
bound is attained for some positive integer \(s\).
Write \( \phi=\Phi(n,p,q),\quad a_s=f_s(n,p,sq)\). 
Since the linear program~\eqref{frac:eq:relaxation}
has rational data, it admits a rational optimal extreme
point \(x\). In particular, \(\phi\) is rational.
Choose a common denominator \(d\) of the coordinates of
\(x\). The integral vector \(dx\) yields a \(d\)-set
coloring with requirement \(dq\) using \(d\phi\) colors.
Together with~\eqref{frac:eq:lower}, this gives
\(a_d=d\phi\). Hence, by~\eqref{frac:eq:fekete},
\(  \lim_{s\to\infty}\frac{a_s}{s}
 =\inf_{s\ge1}\frac{a_s}{s}
 =\phi\).

We next examine the consequences of equality at a single
label size. Let \(d\) be any positive integer for which
\(a_d=d\phi\). Superposing \(k\) copies of an optimal
\(d\)-set coloring on disjoint palettes gives
\( kd\phi\le a_{kd}\le ka_d=kd\phi \quad (k\ge1)\), 
where the first inequality follows from~\eqref{frac:eq:lower}.
Thus equality holds at every positive multiple of \(d\).

For arbitrary \(s\), superposing optimal \(s\)-set and
\(d\)-set colorings on disjoint palettes gives
\(a_{s+d}\le a_s+d\phi\), or equivalently, 
\( a_{s+d}-(s+d)\phi\le a_s-s\phi\). 
Thus the nonnegative difference \(a_s-s\phi\) is
nonincreasing along each residue class modulo \(d\).
Since \(d\phi=a_d\) is an integer, every strict decrease
is by at least one. Consequently, the difference eventually
stabilizes in each residue class.
As there are only \(d\) residue classes, there exists
an integer \(s_0\) such that
\( a_{s+d}=a_s+d\phi \quad \text{for all }s\ge s_0\).

\subsection{Proof of part~\textup{(ii)} of Theorem~\ref{thm:f_s/s}}

The proof of part~\textup{(i)} gives no uniform bound on the period
\(d\) as \(n\) grows. We first derive an explicit error bound
by rounding down the support multiplicities and making up
the deficit on each edge with private colors.

For this first bound we allow \(\lambda=Q\).
Fix \(1\le\lambda\le Q\) and let \(x\) be an optimal
extreme point of~\eqref{frac:eq:relaxation} at requirement \(\lambda\).
We claim that \(x\) has at most \(\binom n2+\binom np\)
positive coordinates. Otherwise, the corresponding columns
of the constraint matrix for the \(\binom n2\) edges and
\(\binom np\) cliques would be linearly dependent.
Hence there exists a nonzero vector \(y\), supported on the positive coordinates of \(x\),
such that adding any multiple of \(y\) to \(x\) leaves
all edge and clique sums unchanged.
Since \(y_F=0\) whenever \(x_F=0\), both
\(x+\varepsilon y\) and \(x-\varepsilon y\) are
nonnegative for sufficiently small \(\varepsilon>0\).
Thus \(x\) is the midpoint of two distinct feasible
solutions, contradicting its extremality.

Give each support \(F\) multiplicity \(\lfloor sx_F\rfloor\)
and write \(\delta_F=sx_F-\lfloor sx_F\rfloor\).
For each edge \(e\in E(K_n)\), add
\( d_e=s-\sum_{F\ni e}\lfloor sx_F\rfloor
     =\sum_{F\ni e}\delta_F \) 
private colors. Since \(d_e\) is a nonnegative integer,
every edge now receives exactly \(s\) colors.

For a \(p\)-set \(P\), let
\(\mathcal F_P=\{F\in\mathcal F:F\cap E(P)\ne\varnothing\}\).
Writing \(S_e\) for the resulting label of \(e\), we have
\begin{align*}
 \left|\bigcup_{e\in E(P)}S_e\right|
 &=\sum_{F\in\mathcal F_P}\lfloor sx_F\rfloor
   +\sum_{e\in E(P)}d_e\\
 &=s\sum_{F\in\mathcal F_P}x_F
   +\sum_{F\in\mathcal F_P}
    \bigl(|F\cap E(P)|-1\bigr)\delta_F\\
 &\ge s\lambda.
\end{align*}
The left-hand side is an integer, so it is at least
\(\lceil s\lambda\rceil\). Thus the coloring is admissible.
The total number of colors used is
\[
 \sum_{F\in\mathcal F}\lfloor sx_F\rfloor
 +\sum_{e\in E}d_e
 =s\Phi(n,p,\lambda)
 +\sum_{F\in\mathcal F}(|F|-1)\delta_F.
\]
Since \(0\le\delta_F<1\) for every \(F\) and at most
\(\binom n2+\binom np\) of the \(\delta_F\) are nonzero, it follows
from~\eqref{frac:eq:lower} that
\begin{equation}\label{frac:eq:fixed-host}
 0\le f_s(n,p,\lceil s\lambda\rceil)-s\Phi(n,p,\lambda)
 \le \left(\tbinom n2-1\right)
     \left(\tbinom n2+\tbinom np\right).
\end{equation}

For fixed \(n,p\), dividing~\eqref{frac:eq:fixed-host} by \(s\)
and letting \(s\to\infty\) extends the limit in 
part~\textup{(i)} to every real \(1\le\lambda\le Q\). We obtain
\[
 \lim_{s\to\infty}
 \frac{f_s(n,p,\lceil s\lambda\rceil)}s
 =\Phi(n,p,\lambda).
\]

\medskip
After division by \(s\), the upper bound in
\eqref{frac:eq:fixed-host} is of order \(n^{p+2}/s\)
for fixed \(p\). To obtain the logarithmic dependence on
\(n\) in part~\textup{(ii)}, we instead sample supports
independently and then trim each edge label to size \(s\).
We first raise the fractional requirement slightly to
compensate for the colors lost in trimming.

We now require \(1\le\lambda<Q\) so that there is room
to increase the requirement. Put \(a=(\lambda+Q)/2\). 
To control the cost of this increase, we first bound
\(\Phi(n,p,a)\) independently of \(n\).
Choose \(0<\theta<1\) so that \( \frac{1-(1-\theta)^Q}{\theta}\ge a\). 
Such a choice exists since the left-hand side tends to \(Q\) as \(\theta\to0\). 
Form a random subset \(\mathcal R\) of \(E\) by including each edge independently with probability \(\theta\).
Assign weight \(\Pr(\mathcal R=F)/\theta\) to each nonempty \(F\).
The supports containing a given edge have total weight one,
and those meeting a given \(E(P)\) have total weight
\([1-(1-\theta)^Q]/\theta\). Thus \(\Phi(n,p,a)\le1/\theta\).

For \(0\le\eta\le a-\lambda\), take a convex combination of
optimal solutions at \(\lambda\) and \(a\), giving the latter weight \(\eta/(a-\lambda)\). 
This solution is feasible at \(\lambda+\eta\), so
\[
 \Phi(n,p,\lambda+\eta)-\Phi(n,p,\lambda)
 \le\frac{\eta}{\theta(a-\lambda)}.
\]
Since \(\Phi(n,p,\cdot)\) is nondecreasing,
\(\Phi(n,p,\lambda+\eta)\le\Phi(n,p,a)\le1/\theta\).
The edge constraints give the lower bound \(1\).
Thus, with \(\kappa=\theta^{-1}\max\{1,(a-\lambda)^{-1}\}\),
we have
\begin{equation}\label{frac:eq:margin-cost}
 1\le\Phi(n,p,\lambda+\eta)\le \kappa,\qquad
 \Phi(n,p,\lambda+\eta)-\Phi(n,p,\lambda)\le \kappa\eta.
\end{equation}

\medskip
We now choose the sample size so that the expected number
of colors per edge lies between \((1+\delta)s\) and
\((1+\delta)s+1\). A deviation of at most \(\delta s\)
in either direction then leaves each edge with at least
\(s\) colors and at most \(2\delta s+1\) excess colors.
To cover this loss on all \(Q\) edges of a clique as well
as a deviation of \(\delta s\) on the clique itself,
we take
\[
 \xi =\sqrt{\kappa(p+3)},\qquad
 \delta=\xi \sqrt{\frac{\log(2n)}s},\qquad
 \eta=(2Q+2)\delta.
\]
Choose \(C_0=C_0(p,\lambda)\) large enough that \(s\ge C_0\log(2n)\) implies
\begin{equation}\label{frac:eq:rounding-conditions}
 \delta\le\tfrac12,\qquad \eta\le a-\lambda,\qquad
 \delta s\ge Q+1.
\end{equation}
This is possible since \(\delta\le \xi /\sqrt{C_0}\) and \(\delta s\ge \xi \sqrt{C_0}\log(2n)\).

Let \(x\) be an optimal solution at \(\lambda+\eta\), and put
\[
 \phi_\eta=\Phi(n,p,\lambda+\eta),\qquad
 r=\lceil(1+\delta)s\phi_\eta\rceil.
\]
For each of \(r\) distinct colors, independently choose
its support \(F\) with probability \(x_F/\phi_\eta\).
Let \(X_e\) count the colors on edge \(e\), and let \(Y_P\)
count the distinct colors on \(E(P)\).
By the constraints on \(x\),
\[
 (1+\delta)s\le\mathbb E X_e=\frac r\phi_\eta\le(1+\delta)s+1,
 \quad
 \mathbb E Y_P\ge(1+\delta)s(\lambda+\eta).
\]
By \eqref{frac:eq:margin-cost} and \eqref{frac:eq:rounding-conditions},
\(r\le(1+\delta)s\phi_\eta+1\le2\kappa s\).

Each \(X_e\) and each \(Y_P\) is a sum of \(r\) independent
indicators, one per color. For any one of these variables \(Z\),
Hoeffding's inequality~\cite{Hoeffding} gives
\[
 \Pr\bigl(|Z-\mathbb EZ|\ge\delta s\bigr)
 \le2\exp\left(-\frac{2\delta^2s^2}{r}\right)
 \le2\exp\left(-\frac{\delta^2s}{\kappa}\right).
\]
A union bound over the \(\binom n2+\binom np\le 2n^p\) variables gives a failure
probability of at most
\[
 4n^p\exp\left(-\frac{\delta^2s}{\kappa}\right)
 =4n^p(2n)^{-(p+3)}<1.
\]
We may therefore fix an outcome in which
\begin{equation}\label{frac:eq:sampled-counts}
 \begin{aligned}
  s\le X_e&\le s+2\delta s+1 &&(e\in E(K_n)),\\
  Y_P&\ge s\lambda+s\eta-\delta s
     &&\left(P\in\binom{[n]}p\right).
 \end{aligned}
\end{equation}

By~\eqref{frac:eq:sampled-counts}, we may now retain any
\(s\) colors on each edge, deleting at most \(2\delta s+1\)
colors from its label. Thus each \(K_p\) loses at most
\(Q(2\delta s+1)\) distinct colors. Our choice of \(\eta\)
leaves at least
\[
 s\lambda+s\eta-\delta s-Q(2\delta s+1)
 =s\lambda+\delta s-Q
 \ge s\lambda+1\ge\lceil s\lambda\rceil
\]
colors on each \(K_p\). The resulting coloring is admissible
and uses at most \(r\) colors. Finally, \eqref{frac:eq:margin-cost}
gives
\[
 \begin{aligned}
 r-s\Phi(n,p,\lambda)
 &\le s\bigl(\phi_\eta-\Phi(n,p,\lambda)\bigr)+\delta s\phi_\eta+1\\
 &\le s \kappa \eta +\kappa s\delta+1
 \le \bigl((2Q+3)\kappa +1\bigr)s\delta.
 \end{aligned}
\]
Dividing by \(s\) and using \eqref{frac:eq:lower} proves
part~\textup{(ii)} with \(C_1=\bigl((2Q+3)\kappa +1\bigr)\xi \).

%-------------------------------------
% example of seven vertices
%-------------------------------------

\subsection{An arithmetic obstruction on seven vertices}

By integrality, \eqref{frac:eq:lower} gives
\(f_s(n,p,sq)\ge\lceil s\Phi(n,p,q)\rceil\).
For \((n,p,q)=(7,4,5)\), this bound is attained when
\(s\equiv0,1\pmod{15}\) but is strict when
\(s\equiv14\pmod{15}\).

\begin{example}\label{ex:seven-vertex}
Here \(a_s=f_s(7,4,5s)\) for \(s\ge1\).
\begin{enumerate}[label=\textup{(\roman*)}]
\item We have 
\( \Phi(7,4,5)=\frac{91}{15}<7=f(7,4,5), \  a_{15}=91 \). 
Moreover, \(a_s=s\Phi(7,4,5)\) if and only if \(15\mid s\).

\item For every positive integer \(s\equiv14\pmod{15}\),
\( a_s\ge\left\lceil\frac{91s}{15}\right\rceil+1\). 

\item For all sufficiently large \(s\),
\(a_{s+15}=a_s+91\). The least positive integer \(d\)
for which \(a_{s+d}-a_s\) is eventually constant is \(15\).
\end{enumerate}
\end{example}

\begin{proof}

Identify the seven vertices with \(\mathbb Z_7\). Regard each
nonempty support \(F\subseteq E(K_7)\) as a graph on this vertex
set. Let \(h(F)\) count the four-sets \(P\)
for which \(F\cap E(P)\ne\varnothing\), and let
\(i_4(F)=35-h(F)\) count the independent four-sets of \(F\).

We first relate the total weight of a fractional coloring
to the number of four-sets met by each support.
For any feasible solution \(x\) of~\eqref{frac:eq:relaxation}
at \((n,p,\lambda)=(7,4,5)\), summing the edge equations
and the four-set inequalities gives
\[
 \sum_F |F|x_F=21,\qquad \sum_F h(F)x_F\ge175.
\]
To bound \(\sum_F x_F\) from below, we therefore seek an
affine upper bound on \(h(F)\) in terms of \(|F|\). 
The supports \(3K_2\cup K_1\) and \(K_3\cup2K_2\) give the points \((|F|,h(F))=(3,27)\) and \((5,35)\), respectively. 
The line through these points gives the bound we need. 
For part~\textup{(ii)} we also need to know how close a support can come to equality.

\begin{claim}\label{claim:seven-support}
For every nonempty \(F\subseteq E(K_7)\),
\begin{equation}\label{eq:seven-support-bound}
 h(F)\le4|F|+15.
\end{equation}
Equality holds if and only if \(F\) is isomorphic to one of
\begin{equation}\label{eq:seven-tight-supports}
 3K_2\cup K_1,\qquad P_3\cup2K_2,\qquad K_3\cup2K_2.
\end{equation}
Every other support satisfies \(h(F)\le4|F|+13\).
\end{claim}

\begin{proof}[Proof of the claim]
Write \(e=|F|\). Each edge lies in ten four-sets, and any
two edges lie together in at least one. Thus \(h(F)=10\)
for \(e=1\) and \(h(F)\le19\) for \(e=2\).

For \(e=3\), a matching gives \(h(F)=30-3=27\) and a triangle
gives \(h(F)=30-12+4=22\). In every other case some two edges
are adjacent, so the three pairs of edges
lie together in at least \(4+1+1=6\) four-sets, counted with
multiplicity. At most one four-set contains all three
edges. Inclusion--exclusion gives \(h(F)\le30-6+1=25\).

For \(e=4\), we show that \(i_4(F)=4\) for \(P_3\cup2K_2\)
and \(i_4(F)\ge6\) otherwise. If \(F\) is a forest, it has
three components, including isolated vertices. Their edge
counts in decreasing order are
\[
 (4,0,0),\qquad (3,1,0),\qquad (2,2,0),\qquad (2,1,1).
\]
In the first case, each of the \(\binom52-4=6\) independent
pairs in the tree extends to an independent four-set by adding
the two isolated vertices. In the second, choose one of the
\(\binom42-3=3\) independent pairs in the larger tree, either
endpoint of the separate edge and the isolated vertex.
In the third, take both leaves of one path, any vertex of the
other path and the isolated vertex. Each of the first three
constructions gives six distinct independent four-sets. In the fourth case,
\(F\cong P_3\cup2K_2\), and the only independent four-sets
consist of both leaves of the path and one endpoint of each
separate edge. There are exactly four.

If \(e=4\) and \(F\) contains a cycle, its nontrivial components
form a four-cycle, a triangle with a pendant edge, or a triangle
and a disjoint edge. In the first two cases the four nonisolated
vertices span exactly two independent pairs, giving
\(4+2\binom32=10\) independent four-sets. In the last case,
taking both isolated vertices and one vertex from each
nontrivial component gives \(3\cdot2=6\).

For \(e=5\), equality in \eqref{eq:seven-support-bound} means
that \(i_4(F)=0\). Equivalently, the complement is a
\(K_4\)-free graph with sixteen edges. By the equality case
of Tur\'an's theorem, it is the complete tripartite graph
with part sizes \(3,2,2\), so \(F\cong K_3\cup2K_2\).
If \(X\) were the unique independent four-set, each vertex
outside \(X\) would have at least two neighbors in \(X\).
Otherwise it would form a second independent four-set with
three of its nonneighbors in \(X\). The three vertices outside
\(X\) would therefore send at least six edges into \(X\),
a contradiction. Finally, for \(e\ge6\),
\(h(F)\le35\le4e+13\).
\end{proof}

By Claim~\ref{claim:seven-support}, 
\( 175\le\sum_F h(F)x_F\le4\cdot21+15\sum_F x_F\). 
Together with \eqref{frac:eq:lower}, this gives
\begin{equation}\label{eq:seven-lower}
 \Phi(7,4,5)\ge\frac{91}{15},\qquad
 a_s\ge\left\lceil\frac{91s}{15}\right\rceil
 \quad(s\ge1).
\end{equation}
We next show that the bound on \(a_s\) is attained for
\(s\equiv0,1\pmod{15}\). For \(s\equiv14\pmod{15}\), we will
use the gap in Claim~\ref{claim:seven-support} to rule out equality.

We now construct an admissible \(15\)-set coloring with
\(91\) colors to show that \(\Phi(7,4,5)=91/15\).
Such a coloring has \(21\cdot15=315\) edge--color incidences.
Since \(4\cdot315+15\cdot91=35\cdot75\), every support
must attain equality in~\eqref{eq:seven-support-bound}.
If we use only the first and third types
in~\eqref{eq:seven-tight-supports}, the two counts force
\(70\) supports of size three and \(21\) of size five,
counted with multiplicity. Both numbers are divisible by
seven, suggesting a construction by translation in
\(\mathbb Z_7\).

Write \(ab\) for the edge \(\{a,b\}\) and \(abcd\) for the
four-set \(\{a,b,c,d\}\). For each row of
Table~\ref{tab:seven-certificate} and each \(j\in\mathbb Z_7\),
introduce \(w\) distinct colors with support \(F+j\), obtained
by adding \(j\) to both endpoints of every edge in \(F\).
We say that \(F+j\) misses \(P\) if \((F+j)\cap E(P)=\varnothing\).
For instance, in the first row the translates missing \(0124\)
are exactly those with \(j\in\{0,1,2,4\}\).
Each orbit of edges or four-sets has size seven, since no
nonzero translation fixes a nonempty proper subset of
\(\mathbb Z_7\). The columns give representatives of the
three edge orbits and the five four-set orbits.

\begin{table}[htbp]
\centering
\small
\setlength{\tabcolsep}{4pt}
\caption{The cyclic construction on seven vertices. Entries count
translates of \(F\) before multiplication by \(w\).}
\label{tab:seven-certificate}
\begin{tabular}{@{}lrrrrrrrrr@{}}
\toprule
& &\multicolumn{3}{c}{Containing the edge}
 &\multicolumn{5}{c}{Missing the four-set}\\
\cmidrule(lr){3-5}\cmidrule(l){6-10}
\(F\)&\(w\)&\(01\)&\(02\)&\(03\)&\(0123\)&\(0124\)&\(0125\)&\(0134\)&\(0135\)\\
\midrule
\(\{15,23,46\}\)       &2&1&1&1&1&4&1&1&1\\
\(\{13,26,45\}\)       &2&1&1&1&1&1&4&1&1\\
\(\{16,25,34\}\)       &6&1&1&1&2&1&1&2&2\\
\(\{01,02,12,36,45\}\) &1&3&1&1&0&0&0&0&0\\
\(\{01,05,15,24,36\}\) &2&1&2&2&0&0&0&0&0\\
\midrule
Weighted total&&15&15&15&16&16&16&16&16\\
\bottomrule
\end{tabular}
\end{table}

There are \(7(2+2+6+1+2)=91\) colors. The weighted totals
show that each edge receives \(15\) colors and each four-set
is missed by \(16\) colors, so its edges receive \(91-16=75\)
distinct colors. Hence
\[
 \frac{91}{15}\le\Phi(7,4,5)\le\frac{a_{15}}{15}\le\frac{91}{15}.
\]
Since \(91/15\) is in lowest terms, equality
\(a_s=s\Phi(7,4,5)\) requires \(15\mid s\). Superposing
copies of the construction gives equality at every such \(s\).

For the ordinary coloring, assign to \(xy\) the color \(x+y\)
in \(\mathbb Z_7\). Adjacent edges have distinct colors.
Two repetitions on a four-set would therefore give, after
relabeling, \(x+y=z+w\) and \(x+z=y+w\). Subtracting gives
\(2(y-z)=0\), a contradiction. Thus \(a_1\le7\), and
\eqref{eq:seven-lower} gives equality. This proves
part~\textup{(i)}. Adding this ordinary coloring on a disjoint
palette to copies of the cyclic construction and using
\eqref{eq:seven-lower}, we obtain
\( a_{15t}=91t \ (t\ge1)\) and \( a_{15t+1}=91t+7 \ (t\ge0)\). 

\medskip

To prove part~\textup{(ii)}, fix \(s=15t+14\) with \(t\)
a nonnegative integer. 
By~\eqref{eq:seven-lower}, it suffices to rule out an
admissible coloring with exactly
\[
 r=\left\lceil\frac{91s}{15}\right\rceil=91t+85
\]
colors. Suppose such a coloring exists, and let
\(F_1,\ldots,F_r\) be its color supports, counted with
multiplicity. Since \(15r-91s=1\), we examine the slack
in the two inequalities leading to~\eqref{eq:seven-lower}.

For a support \(F\) and a four-set \(P\), put
\[
 \sigma(F)=4|F|+15-h(F),\qquad
 \delta(P)=\left|\bigcup_{e\in E(P)}S_e\right|-5s.
\]
Both quantities are nonnegative integers.
The first measures the slack in~\eqref{eq:seven-support-bound},
and the second measures the excess over the local requirement.
Counting incidences between colors and four-sets in two ways
gives
\[ \sum_{i=1}^r\sigma(F_i)
 +\sum_{P\in\binom{\mathbb Z_7}4}\delta(P)
 =4\sum_{i=1}^r|F_i|+15r-175s=15r-91s=1.\]
By Claim~\ref{claim:seven-support}, each \(\sigma(F_i)\)
is either zero or at least two.
Hence every support is one of the three types
in~\eqref{eq:seven-tight-supports}, and there is a unique
four-set \(P_0\) with \(\delta(P_0)=1\).
All other four-sets \(P\) satisfy \(\delta(P)=0\).

For a vertex \(v\), let \(i_4(F;v)\) count the independent
four-sets of \(F\) containing \(v\). This number is even for
each of the three types. For \(3K_2\cup K_1\) it is eight at
the isolated vertex and four elsewhere. For \(P_3\cup2K_2\)
it is zero at the center of the path, four at each leaf and
two elsewhere. For \(K_3\cup2K_2\) it is always zero.
Since exactly \(\binom63=20\) four-sets contain \(v\),
\[
 \sum_{P\ni v}\delta(P)
 =20(r-5s)-\sum_{i=1}^r i_4(F_i;v)
\]
is even. For \(v\in P_0\), however, the left-hand side
is one. This contradiction rules out equality
in~\eqref{eq:seven-lower}.
Since \(a_s\) is an integer, we conclude that
\( a_s\ge\left\lceil\frac{91s}{15}\right\rceil+1\), as claimed.

\medskip
For part~\textup{(iii)}, the equality
\(a_{15}=15\Phi(7,4,5)\) allows us to take \(d=15\)
in the proof of Theorem~\ref{thm:f_s/s}\textup{(i)}.
Thus \(a_{s+15}=a_s+91\) for all sufficiently large \(s\).

It remains to show that every possible step is divisible
by \(15\). Suppose \(a_{s+d}=a_s+c\) for all sufficiently
large \(s\), where \(d\) is a positive integer. Fix such an
\(s\). Iterating and using Theorem~\ref{thm:f_s/s}\textup{(i)}
gives
\[
 \frac{91}{15}
 =\lim_{k\to\infty}\frac{a_{s+kd}}{s+kd}
 =\lim_{k\to\infty}\frac{a_s+kc}{s+kd}
 =\frac cd.
\]
Since \(c\) is an integer, \(15\mid d\). This proves
part~\textup{(iii)}.
\end{proof}

%======================================
%AI declaration
%======================================

\section*{Declaration of Generative AI and AI-assisted technologies in the writing process}
During the preparation of this manuscript, we used generative AI to assist with English revision and presentation of proofs, 
\LaTeX\ editing, and checking of mathematical arguments and references. All core mathematical ideas and conclusions are our own. 
We reviewed and revised all AI-assisted content, independently verified all mathematical statements and cited references, 
and take full responsibility for the final manuscript.

%======================================
%bib
%======================================


\begin{thebibliography}{99}

\bibitem{BCDthresholds}
Bennett, P., Cushman, R., Dudek, A.:
Generalized Ramsey numbers at the linear and quadratic thresholds.
\emph{Electron. J. Combin.} \textbf{32}(1), P1.16 (2025).
\url{https://doi.org/10.37236/12659}

\bibitem{BCD58}
Bennett, P., Cushman, R., Dudek, A.:
The generalized Ramsey number $f(n,5,8)=\frac67n+o(n)$.
\emph{J. Graph Theory} \textbf{112}(3), 209--234 (2026).
\url{https://doi.org/10.1002/jgt.70015}

\bibitem{BCDP}
Bennett, P., Cushman, R., Dudek, A., Pra\l{}at, P.:
The Erd\H{o}s--Gy\'arf\'as function
$f(n,4,5)=\frac56n+o(n)$---so Gy\'arf\'as was right.
\emph{J. Combin. Theory Ser. B} \textbf{169}, 253--297 (2024).
\url{https://doi.org/10.1016/j.jctb.2024.07.001}

\bibitem{BDLPnonintegral}
Bennett, P., Delcourt, M., Li, L., Postle, L.:
On generalized Ramsey numbers in the non-integral regime.
\emph{Electron. J. Combin.} \textbf{33}(2), P2.18 (2026).
\url{https://doi.org/10.37236/14326}

\bibitem{Brouwer}
Brouwer, A.E.: Optimal packings of $K_4$'s into a $K_n$.
\emph{J. Combin. Theory Ser. A} \textbf{26}(3),
278--297 (1979).
\url{https://doi.org/10.1016/0097-3165(79)90105-5}

\bibitem{Brouwer17}
Brouwer, A.E.: \(A(17,6,4)=20\) or the nonexistence of
the scarce design \(\mathrm{SD}(4,1;17,21)\).
Report ZW 62/75, Stichting Mathematisch Centrum, Amsterdam (1975).
\url{https://ir.cwi.nl/pub/6883}

\bibitem{BES}
Brown, W.G., Erd\H{o}s, P., S\'os, V.T.:
Some extremal problems on $r$-graphs.
In: Harary, F. (ed.)
\emph{New Directions in the Theory of Graphs},
pp.~53--63. Academic Press, New York (1973).

\bibitem{CHL}
Chao, T.-W., Huang, X., Liu, H.:
Asymptotics of the Brown--Erd\H{o}s--S\'os problem at integer exponents.
Preprint (2026). \href{https://arxiv.org/abs/2609.38115v1}{arXiv:2609.38115v1}

\bibitem{CFLS}
Conlon, D., Fox, J., Lee, C., Sudakov, B.:
The Erd\H{o}s--Gy\'arf\'as problem on generalized Ramsey numbers.
\emph{Proc. Lond. Math. Soc.} (3) \textbf{110}(1), 1--18 (2015).
\url{https://doi.org/10.1112/plms/pdu049}

\bibitem{DPmatching}
Delcourt, M., Postle, L.:
Finding an almost perfect matching in a hypergraph avoiding forbidden submatchings.
\emph{J. Lond. Math. Soc.} \textbf{114}(2), e70660 (2026).
\url{https://doi.org/10.1112/jlms.70660}

\bibitem{EG}
Erd\H{o}s, P., Gy\'arf\'as, A.:
A variant of the classical Ramsey problem.
\emph{Combinatorica} \textbf{17}(4), 459--467 (1997).
\url{https://doi.org/10.1007/BF01195000}

\bibitem{EHR}
Erd\H{o}s, P., Hajnal, A., Rado, R.:
Partition relations for cardinal numbers.
\emph{Acta Math. Acad. Sci. Hungar.} \textbf{16}, 93--196 (1965).

\bibitem{Fekete}
Fekete, M.:
\"Uber die Verteilung der Wurzeln bei gewissen
algebraischen Gleichungen mit ganzzahligen Koeffizienten.
\emph{Math. Z.} \textbf{17}, 228--249 (1923).
\url{https://doi.org/10.1007/BF01504345}

\bibitem{GHPSZ}
Gomez-Leos, E., Heath, E., Parker, A., Schwieder, C., Zerbib, S.:
New bounds on the generalized Ramsey number $f(n,5,8)$.
\emph{Discrete Math.} \textbf{347}(7), 114012 (2024).
\url{https://doi.org/10.1016/j.disc.2024.114012}

\bibitem{Hoeffding}
Hoeffding, W.:
Probability inequalities for sums of bounded random variables.
\emph{J. Amer. Statist. Assoc.} \textbf{58}, 13--30 (1963).
\url{https://doi.org/10.1080/01621459.1963.10500830}

\bibitem{JM}
Joos, F., Mubayi, D.:
Ramsey theory constructions from hypergraph matchings.
\emph{Proc. Amer. Math. Soc.} \textbf{152}(11), 4537--4550 (2024).
\url{https://doi.org/10.1090/proc/16413}

\bibitem{Kirkman}
Kirkman, T.P.:
On a problem in combinations.
\emph{Cambridge and Dublin Math. J.}
\textbf{2}, 191--204 (1847).

\bibitem{McD}
McDiarmid, C.:
On the method of bounded differences.
In: \emph{Surveys in Combinatorics, 1989}.
London Math. Soc. Lecture Note Ser., vol.~141, pp.~148--188.
Cambridge University Press, Cambridge (1989).
\url{https://doi.org/10.1017/CBO9781107359949.008}

\bibitem{ReidRosa}
Reid, C., Rosa, A.:
Steiner systems $S(2,4,v)$---a survey.
\emph{Electron. J. Combin.}, Dynamic Survey DS18 (2010).
\url{https://doi.org/10.37236/39}

\bibitem{SU}
Scheinerman, E.R., Ullman, D.H.:
\emph{Fractional Graph Theory: A Rational Approach to the Theory of Graphs}.
Wiley-Interscience Series in Discrete Mathematics and Optimization.
John Wiley \& Sons, New York (1997).

\bibitem{Stinson19}
Stinson, D.: Determination of a packing number.
\emph{Ars Combin.} \textbf{3}, 89--114 (1977).

\end{thebibliography}
\end{document}